\documentclass{amsart}
\usepackage{booktabs}
\usepackage{mathrsfs,latexsym,bm}
\usepackage{caption}
\usepackage{multirow}

\usepackage{amsmath,amssymb,mathtools}
\usepackage{cite,url}
\usepackage{subfigure}
\usepackage{xcolor,graphicx}
\usepackage[flushleft]{threeparttable}
\usepackage{textcomp}
\usepackage[toc,page]{appendix}

\usepackage[normalem]{ulem}

\numberwithin{equation}{section}

\usepackage{hyperref}

\usepackage[capitalize,nameinlink,noabbrev]{cleveref}

\newcommand{\be}{\begin{equation}}
\newcommand{\ee}{\end{equation}}
\newcommand{\re}{\mathbb{R}}
\newcommand{\cpx}{\mathbb{C}}

\newcommand*{\idxEi}{\mathcal{E}_i}
\newcommand*{\idxIi}{\mathcal{I}_i}

\renewcommand*{\geq}{\geqslant}
\renewcommand*{\leq}{\leqslant}
\renewcommand*{\ge}{\geqslant}
\renewcommand*{\le}{\leqslant}

\newcommand*{\Set}[1]{\mathbb{#1}}
\newcommand*{\sC}{\Set{C}}

\newcommand*{\sN}{\Set{N}}
\newcommand*{\sR}{\Set{R}}

\newcommand{\Min}{\min\limits}
\newcommand{\Max}{\max\limits}

\newcommand*{\rlf}{\mathscr{R}}

\newcommand{\lmd}{\lambda}
\newcommand{\mc}[1]{\mathcal{#1}}

\newcommand{\xmi}{x_{-i}}
\newcommand{\xpi}{x_i}
\newcommand{\ddd}{,\ldots,}
\newcommand{\N}{\mathbb{N}}
\newcommand{\bbm}{\begin{bmatrix}}
\newcommand{\ebm}{\end{bmatrix}}
\newcommand{\Rni}{\mathbb{R}^{n_{i}}}
\newcommand{\fpi}{f_{i}}

\newcommand*{\normtwo}[1]{\left\Vert #1 \right\Vert}
\newcommand*{\ceil}[1]{\left\lceil #1 \right\rceil}

\newcommand*{\pd}[2]{\frac{\partial #1}{\partial #2}}

\newcommand{\baray}{\begin{array}}
\newcommand{\earay}{\end{array}}

\newcommand{\bfd}{\bm{d}}

\newcommand{\T}{T}
\DeclareMathOperator{\Ideal}{Ideal}

\DeclareMathOperator{\Qmod}{Qmod}
\newcommand{\Qm}{\Qmod}

\newcommand{\iq}{\mbox{IQ}}
\DeclareMathOperator{\IQ}{IQ}
\renewcommand{\iq}{\IQ}

\DeclareMathOperator{\V}{V}

\DeclareMathOperator{\st}{s.t.}

\DeclareMathOperator{\diag}{diag}
\DeclareMathOperator{\rank}{rank}
\DeclareMathOperator{\cod}{codim}

\theoremstyle{plain}
\newtheorem{theorem}{Theorem}[section]
\newtheorem{lemma}[theorem]{Lemma}

\newtheorem{proposition}[theorem]{Proposition}
\newtheorem{assumption}[theorem]{Assumption}

\theoremstyle{definition}

\newtheorem{example}[theorem]{Example}
\newtheorem{algorithm}[theorem]{Algorithm}

\newtheorem{remark}[theorem]{Remark}

\begin{document}

\title[Second-order conditions and local GNEs]
{Second-order optimality conditions and local solutions for generalized Nash equilibrium problems of polynomials}

\author[Zhiyu Jing]{Zhiyu Jing}
	\address[Zhiyu Jing]{
		Department of Mathematics,
		Hong Kong Baptist University,
		Kowloon Tong, Kowloon, Hong Kong.}
	\email{25480863@life.hkbu.edu.hk}
	\thanks{}

\author[Xindong Tang]{Xindong Tang}
	\address[Xindong Tang]{
		Department of Mathematics,
		Hong Kong Baptist University,
		Kowloon Tong, Kowloon, Hong Kong.
		Institute for Research and Continuing Education, 
		Hong Kong Baptist University,
		Shenzhen, China.}
	\email{xdtang@hkbu.edu.hk}
	\thanks{}

\author[Wenjie Zhao]{Wenjie Zhao}
	\address[Wenjie Zhao]{
		School of Mathematics and Statistics,
		Hunan First Normal University, 
		Changsha 410205, Hunan, China.}
	\email{zhaowj@hnfnu.edu.cn}

\author[Guangming Zhou]{Guangming Zhou}
\address[Guangming Zhou]{
	Hunan Key Laboratory for Computation and Simulation in Science and Engineering, 
	School of Mathematics and Computational Science, 
	Xiangtan University, Xiangtan 411105, Hunan, China.}
\email{zhougm@xtu.edu.cn}

\begin{abstract}
For a generalized Nash equilibrium problem (GNEP), a strategy profile is a local generalized Nash equilibrium (GNE) if each player’s strategy is a local solution to that player’s optimization problem with the other players’ strategies held fixed. We study the second-order optimality conditions for GNEPs given by polynomials and use them to find local GNEs. When all players have quasi-linear constraints, we give a basic semialgebraic representation of the set of $H$-GNEs, which are Karush-Kuhn-Tucker points that satisfy the second-order necessary optimality conditions for every player. Based on this representation, we formulate matrix polynomial optimization problems for computing $H$-GNEs as candidates for local GNEs, and solve them using the matrix Moment-SOS hierarchy. Also, we check the local optimality of $H$-GNEs by applying the second-order sufficient conditions and solving polynomial optimization problems. Furthermore, we extend our approach to GNEPs in which some or all players have a single nonlinear constraint and the remaining players have quasi-linear constraints. We show that our method is guaranteed to find all $H$-GNEs, if there are finitely many of them, under some constraint qualifications. Moreover, we show that when the GNEP is given by generic polynomials and each player’s objective has degree at least two in that player’s own strategy variables, all $H$-GNEs are local GNEs. Numerical experiments are presented to show the effectiveness of our method.
\end{abstract}



\maketitle

\section{Introduction}
\label{sect:intro}

The generalized Nash equilibrium problems (GNEPs) are a class of games that determines strategies for a group of players so that 
each player's benefit cannot be improved for the given strategy by other players.
Suppose there are $N$ players, and the $i$th player's strategy 
is represented by the $n_i$-dimensional real vector
$x_i\coloneqq (x_{i,1},\ldots, x_{i,n_i}) \in \re^{n_i}$.
The total dimension $n \coloneqq  n_1+ n_2 + \cdots + n_N.$
Let $x  \coloneqq  (x_1,\ldots,x_N)$.
For convenience, we also denote
\[
x = (x_i, x_{-i}),\quad \mbox{with}\quad
x_{-i}\, \coloneqq \, (x_1,\ldots,x_{i-1},x_{i+1},\ldots,x_N).
\]
Consider the $i$th player's optimization problem
\be
\label{eq:GNEP}
\mbox{F}_i(x_{-i}): \,
\left\{ \begin{array}{cl}
\min\limits_{x_i\in \Rni}  &  \fpi(x_i,x_{-i}) \\
\st & g_{i,j}(x_i,x_{-i}) = 0 \quad (j \in \idxEi), \\
    & g_{i,j}(x_i,x_{-i}) \geq 0 \quad (j \in \idxIi).
\end{array} \right.
\ee
Suppose $\mc{E}_i\cup \mc{I}_i = [m_i]$ for every $i$.
Let $g_i=(g_{i,1}\ddd g_{i,m_i})$ and define the feasible set of player $i$ by
\[
X_i(x_{-i}) \coloneqq
\left\{ x_i\in\re^{n_i} :
\begin{array}{ll}
g_{i,j}(x_i,x_{-i})=0 & (j\in\idxEi),\\
g_{i,j}(x_i,x_{-i})\geq 0 & (j\in\idxIi)
\end{array}
\right\}.
\]
The entire feasible set of the GNEP is
\be\label{eq:X}
X \, \coloneqq \, \Big \{ (x_1\ddd x_N) : \,
 \xpi \in X_i(\xmi)
\,\, \text{for all} \, \,  i = 1,\ldots, N \Big \}.
\ee
Let $u=(u_1,\ldots,u_N)\in X$ be a feasible point.
In this paper, we consider the following notions of equilibrium for GNEPs.
\begin{itemize}
    \item We call $u$ a \emph{generalized Nash equilibrium} (GNE)
    if each $u_i$ is a global minimizer of $\mbox{F}_i(u_{-i})$.

    \item We call $u$ a \emph{local GNE} if each $u_i$ is a local
    minimizer of $\mbox{F}_i(u_{-i})$, i.e., for each $i\in[N]$,
    there exists a neighborhood $\mc{O}_i$ of $u_i$ such that
    \[
    \fpi(u_i,u_{-i}) \le \fpi(x_i,u_{-i}),
    \quad \forall\, x_i\in \mc{O}_i\cap X_i(u_{-i}).
    \]

    \item We call $u$ a \emph{spurious local GNE} if it is a local
    GNE but not a GNE.

    \item We call $u$ an \emph{$H$-GNE} if there exist Lagrange
    multipliers satisfying the Karush--Kuhn--Tucker (KKT) conditions
    \eqref{def:critical} and the second-order necessary optimality
    condition (SONC) \eqref{def:sonc} for every player.
\end{itemize}
It is clear that every GNE is a local GNE. Under suitable constraint
qualifications, every local GNE satisfies the KKT conditions
and the SONC, and hence is an $H$-GNE.

GNEPs are powerful modeling tools that are applied to various fields.
We refer to~\cite{Pang2005GNE-QVI,Facchinei2010GNE-Penalty,Bianchi2020ComNetworks,Frutos2019Pollution,Nagurney2019SupplyChain} for some recent applications of GNEPs.
Despite its broad applications in different areas, solving GNEPs is, in general, a computationally challenging task, especially for nonconvex problems.
For GNEPs, there exist the {\it Karush-Kuhn-Tucker} (KKT) conditions by composing the optimality conditions of $\mbox{F}_i(x_{-i})$ for each $i$;
see Section~\ref{sc:KKT_LME} for more details.
There exist methods that apply the KKT condition for finding GNEs, such as~\cite{Dreves2011GNE-KKT,Tang2023PolyHomoGNE,Facchinei2009GNE-Newton}.
Various reformulations for GNEPs have been developed to solve GNEPs,
such as the (quasi) variational inequality approach~\cite{Pang2005GNE-QVI,FacchineiPang2009GNE-VI}, 
and the Nikaido-Isoda function approach~\cite{Heusinger2009GNE-NIFuction}. 
Techniques for solving constrained optimization problems are extended for solving GNEPs,
we refer to~\cite{Facchinei2010GNE-Penalty,Pang2022Penalty} for the penalty method,~\cite{Kanzow2016GNE-AugLag} for an augmented Lagrangian method,~\cite{Facchinei2011GaussSeidel,NieTang2021GauSeidGNE} for the Gauss-Seidel method,
and~\cite{Borgens2021GNE-ADMM} for an ADMM method. 
Interested readers are referred to~\cite{Facchinei2010GNEP-Survey,Fischer2014GNE-Survey} for general surveys of GNEPs.

Recently, semidefinite relaxation methods based on the {\it Lagrange multiplier expressions} (LMEs) and the Moment-SOS hierarchy are proposed to find (global) GNEs for GNEPs of polynomials, i.e., every $f_i$ and $g_{i,j}$ in (\ref{eq:GNEP}) are polynomial functions in $x$.
We refer to~\cite{NieTang2023ConvexGNE} for convex GNEPs, and~\cite{NieTang2023NEP,NieTangZhong2023RationalGNE} for nonconvex NEPs and GNEPs of polynomials.
By considering the KKT conditions of GNEPs, this method guarantees to find all GNEs when there are finitely many of them, or detect the nonexistence of GNEs, under the assumption that the GNEP has finitely many KKT points.
It is shown in~\cite{NieTang2022DegreeGNE} that when the GNEP is given by generic polynomials, there are finitely many KKT points.
However, we remark that for nonconvex GNEPs, the method in~\cite{NieTang2023NEP,NieTangZhong2023RationalGNE} relies on {\it feasible extensions} to preclude the KKT points that are not GNEs, and they are designed to find global GNEs.
That is, this method may not find local GNEs, even if there exist some.
The partial LME method proposed in~\cite{NieTang2024GNE-Quasilinear} computes all KKT points of GNEPs with {\it quasi-linear} constraints (see (\ref{eq:gij}) below), when there are finitely many of them.
The polyhedral homotopy method~\cite{Tang2023PolyHomoGNE} also finds all KKT points under some assumptions.
One may select local GNEs when all KKT points are obtained.
Nonetheless, when there are infinitely many KKT points, these methods cannot find all of them.
Consequently, it is possible that there exist some local GNEs, but none of them can be computed by these methods.

\subsection*{Contributions}
This paper studies how to exploit second-order optimality conditions for finding local GNEs.
Under some constraint qualification conditions, every local GNE satisfies the KKT condition and the second order necessary optimality conditions (SONC).
We refer to Sections~\ref{sc:KKT_LME} and \ref{sc:KKT_SONC} for these conditions.
Particularly, we call the feasible point $x\in X$ an {\it H-GNE} if it satisfies both KKT conditions and the SONC.

We mainly consider two cases of GNEPs of polynomials.
One is the GNEPs with {\it quasi-linear constraints}: the tuple of constraints $g_i = (g_{i,1}, \ldots, g_{i,m_i})$
is such that for each $j\in [m_i] \coloneqq \{1,\ldots, m_i\}$, it holds
\be   \label{eq:gij}
g_{i,j}(x) \,=\, (a_{i,j})^Tx_i-b_{i,j}(x_{-i}),
\ee
where each $a_{i,j}$ is a constant $n_i$-dimensional real vector
and $b_{i,j}(x_{-i})$ is a scalar polynomial in $\xmi$.
Moreover, we consider the case where some players each have exactly one constraint, which is nonlinear, i.e., $m_i = 1$ for these players, while the remaining players have quasi-linear constraints.
Our main contributions are:
\begin{itemize}
	\item
	For GNEPs with quasi-linear constraints, we give a basic semialgebraic representation for the set of  $H$-GNEs.
	Based on this representation, we formulate matrix polynomial optimization problems (MPOs) for finding $H$-GNEs.
	We remark that our method does not require solving a separate MPO for each possible combination of active sets.
	Under generic assumptions, this method finds at least one $H$-GNE if any exists, and can find all $H$-GNEs if there are finitely many of them.
	
	\item We extend our approach to the case where some (possibly all) players each have exactly one constraint, which is nonlinear, while the remaining players have quasi-linear constraints.
	A basic semialgebraic representation for $H$-GNEs is given, and MPOs for finding $H$-GNEs are also studied in this case.

	\item We show that there exists a nonempty Zariski open subset of the coefficient space such that, whenever the coefficients of the polynomials defining the GNEP belong to this subset, the second-order sufficient optimality conditions (SOSC) hold at every $H$-GNE. Consequently, the $H$-GNE set coincides with the local GNE set.

	\item We apply the matrix Moment-SOS hierarchy of semidefinite relaxations to solve the resulting MPOs.
	Numerical experiments are presented to show the effectiveness of our method.

\end{itemize}

The rest of this paper is organized as follows.
In Section \ref{sect:prelim}, some basic notion about polynomial optimization, optimality conditions and Lagrange multiplier expressions are given.
Section \ref{sect:gnep-sonc} considers GNEPs with quasi-linear constraints, gives a basic semialgebraic representation for $H$-GNEs and formulate MPOs for finding them.
This approach is further extended in Section \ref{sc:GNEP_nonlinear} to the case where some players each have exactly one constraint, which is nonlinear, while the remaining players have quasi-linear constraints.
Section \ref{sect:solve-pop-pmi} shows that how to apply the matrix Moment-SOS hierarchy to solve MPOs appearing in our algorithms.
Section~\ref{sect:numerical} presents numerical examples of the proposed algorithm.
Some conclusions and discussions are given in Section \ref{sect:conclusions}, and some proofs are given in the appendix.

\section{Preliminaries}
\label{sect:prelim}

\subsection*{Notations}
We use $\sR$, $\sC$ and $\sN$ to denote the set 
of real numbers, complex numbers and nonnegative integers, respectively. 
Let $\deg(f)$ be the degree of the polynomial $f\in\sR[x]$,
where $\sR[x]$ is the set of all polynomials in $x:=(x_1,x_2,\dots,x_n)$ 
whose coefficients are real numbers.
For a degree $d\in\N$, $\sR[x]_d$ stands for the set of all polynomials in $\sR[x]$ 
whose degrees are not greater than $d$.
The symbols $\sC[x]$ and $\sC[x]_d$ can be defined similarly.
For a real number $t$, the symbol $\ceil{t}$ denotes
the smallest integer that is greater than or equal to $t$.
We use $\normtwo{\cdot}$ to represent the standard Euclidean norm, and $|\mathscr{P}|$ means the cardinality of the set $\mathscr{P}$.
For a matrix $A$ or a vector $a$, $A^{\T}$ or $a^{\T}$ denotes the transpose of $A$ or $a$, $A \succeq 0$ means that the matrix $A$ is a symmetric positive semi-definite matrix,
and  $A \succ 0$ means that $A$ is positive definite.
Let $I_r$ be the $r \times r$ identity matrix.
When the dimension is clear, $e_i$ represents the unit vector whose $i$th entry equals $1$ and all other entries are zeros.
We use $\nabla_xf:=(\pd{f}{x_1}, \pd{f}{x_2}, \dots, \pd{f}{x_n})^{\T}$
to express that the gradient of the polynomial $f(x)$, 
in which $\pd{f}{x_i}$ means that the partial derivative 
of $f(x)$ with respect to $x_i$.
The symbol $\nabla_{x}^2f$ denotes the Hessian matrix of the polynomial $f(x)$.
Besides that, $\diag(A_1,A_2,\dots,A_m)$ means a block diagonal matrix whose diagonal blocks 
are $A_1,A_2,\dots,A_m$ where each $A_i$ may be a matrix, a scalar or a polynomial.

For $x=(x_1,x_2,\dots,x_n) \in \sR^n$ and $d \in \sN$,
we define
\[
  \sN_d^n := \{ \alpha\in\sN^n  :  \alpha_1+\alpha_2+\dots+\alpha_n \leq d \},\quad 
  x^\alpha := x_1^{\alpha_1}x_2^{\alpha_2} \dots x_n^{\alpha_n},\quad 
  \alpha \in \sN_d^n.
\]
Let $[x]_d$ be the vector consists of $x^{\alpha}$ for $\alpha \in \sN_d^n$,
\[
  [x]_d := [ \, 1, x_1, x_2, \dots, x_n, x_1^2, x_1x_2, \dots,
    x_1x_n, \dots, x_n^d \, ]^{\T}.
\]
For a polynomial $p\in\re[x]$ and sets of polynomials $I,J\subseteq \re[x]$, we denote
\[ I + J = \{ q_1+q_2 : q_1\in I,\ q_2 \in J  \}, \quad p I \coloneq \{ pq : q\in I \}.  \]
Let $\re[x]^{\ell\times \ell}$ be the set of $\ell$-by-$\ell$ matrices whose entries are polynomials in $\re[x]$, and let $\mc{S}[x]^{\ell}$ be the subset of all $\ell$-by-$\ell$ symmetric polynomial matrices.
For $P\in \re[x]^{\ell\times \ell}$ and $d\in \N$, let $\deg(P):=\max \left\{\deg(P_{ij}): i,j\in [\ell]\right\}$,
\[
\re[x]^{\ell\times \ell}_d \coloneqq \{ P \in \re[x]^{\ell\times \ell} : \deg(P) \le d \},\quad
\mc{S}[x]^{\ell}_d = \re[x]^{\ell\times \ell}_d \cap \mc{S}[x]^{\ell}.
\]

\subsection{Sum of squares polynomials, ideals and quadratic modules}
For a set $I \subset \sR[x]$, if $p + q \in I$ and $pf \in I$
hold for all $p,q \in I$ and $f \in \sR[x]$, then $I$ is an ideal. 
The ideal generated by the polynomial tuple $p=(p_1,p_2,\dots,p_{l_1})$ is 
\[
  \Ideal[p] := p_1\sR[x] + \cdots + p_{l_1}\sR[x].
\]
For the degree $k$, the $2k$ truncation of $\Ideal[p]$ is
\[
 \Ideal[p]_{2k} := p_1 \sR[x]_{2k-\deg(p_1)} + \cdots + p_{l_1} \sR[x]_{2k-\deg(p_{l_1})}.
\]
The real variety of an ideal $I$ is defined as
\[
\V(I) = \{ u \in \sR^n  :  f(u)=0, ~\forall f \in I \}.
\]

We say a polynomial $\sigma\in \sR[x]$ is a sum of squares (SOS) polynomial if $\sigma = \sigma_1^2 + \sigma_2^2 + \dots + \sigma_l^2$ for some $\sigma_1\ddd \sigma_l \in \sR[x]$. 
The set of all SOS polynomials is denoted by $\Sigma[x]$, 
and $\Sigma[x]_d := \Sigma[x] \cap \sR[x]_d$. 
For a given polynomial tuple $q=(q_1,q_2,\dots,q_{l_2})$, 
its quadratic module is 
\[
  \Qmod[q] := \Sigma[x] +  q_1\Sigma[x] + \cdots  +  q_{l_2}\Sigma[x].
\]
Its $2k$ truncation is
\[
\Qmod[q]_{2k} := \Sigma[x]_{2k} +  q_1\Sigma[x]_{2k-\deg(q_1)} + \cdots  +  q_{l_2}\Sigma[x]_{2k-\deg(q_{l_2})}.
\]
Let $Q = (Q_1\ddd Q_{l_3})$ be a tuple of symmetric matrix polynomials such that every $Q_i\in \re[x]^{\ell_i \times \ell_i}$.
For each $i$, we define (let $k$ be such that $2k\ge \deg(Q_i)$)
\[
\begin{gathered}
\Qmod[Q_i] := \left\{ \sigma + v_1^{\T}Q_i v_1 + \cdots + v_t^{\T}Q_i v_t  \left|\begin{array}{c}
	\sigma \in \Sigma[x],\, t \in \sN, \\ v_j \in \sR[x]^{\ell_i},\, j=1\ddd t
\end{array} \right. 
\right\},\\
\Qmod[Q_i]_{2k} := \left\{ \sigma + v_1^{\T}Q_i v_1 + \cdots + v_t^{\T}Q_i v_t  \left|\begin{array}{c}
	\sigma \in \Sigma[x]_{2k},\, t \in \sN, \\ v_j \in \sR[x]^{\ell_i},\, j=1\ddd t,\\
	2\deg(v_j) + \deg(Q_i)\le 2k
\end{array} \right.
\right\}.
\end{gathered}
\]
Furthermore, for the integer $k$ such that $2k\ge \deg(Q_i)$ for all $i$, we let
\[  \begin{gathered}
\Qmod[Q] \coloneqq \Qmod[Q_1] + \cdots + \Qmod[Q_{l_3}],\\   
\Qmod[Q]_{2k} \coloneqq \Qmod[Q_1]_{2k} + \cdots + \Qmod[Q_{l_3}]_{2k}.   
\end{gathered}\]
For polynomial tuples $p$, $q$, and polynomial matrix tuple $Q$,
we let 
\[  \begin{gathered}
\iq[p,q,Q] \coloneq \Ideal[p]+\Qmod[q] +\Qmod[Q] ,\\   
\iq[p,q,Q]_{2k} \coloneq \Ideal[p]_{2k}+\Qmod[q]_{2k} +\Qmod[Q]_{2k}.   
\end{gathered}\]
The symbols $\iq[p,q]$ and $\iq[p,q]_{2k}$ can be defined similarly.

It is clear that any polynomial $f\in \iq[p,q,Q]$ is nonnegative over 
the basic semialgebraic set 
\[
  \mc{G} := \{ x : p(x) = 0, ~q(x) \geq 0, ~Q_i(x) \succeq 0, ~\forall~i \in [l_3] \}.
\]
Nonetheless, the converse is not necessarily true.
We say $\iq[p,q,Q]$ is Archimedean if there exists $R\ge 0$ such that $R-\Vert x\Vert^2 \in \iq[p,q,Q]$.
Obviously, the Archimedean condition for $\iq[p,q,Q]$ implies that $\mc{G}$ is compact.
Moreover, when $\iq[p,q,Q]$ is Archimedean, any polynomial $f$ that is strictly positive on $\mc{G}$ satisfies $f\in \iq[p,q,Q]$.
We refer to~\cite{Klep2010PMPSHS,Nie2023Book,lasserre2024moment,NieHuang2025FinteConvPMI} for more details about matrix and nonnegative polynomials.

\subsection{Moment and localizing moment matrices}
Let $\sR^{\sN_d^n}$ be the space of real vectors indexed by 
$\alpha \in \sN_d^n$. For a truncated multi-sequence (tms) 
$y=(y_{\alpha})_{\alpha\in\sN_d^n} \in \sR^{\sN_d^n}$, 
it gives a Riesz linear functional $\rlf_y$ 
acting on $\sR[x]_d$ as
\[
  f(x) = \sum_{\alpha\in\sN_d^n}f_{\alpha}x^{\alpha} 
         \quad \longmapsto \quad \rlf_y(f)    
       = \sum_{\alpha\in\sN_d^n}f_{\alpha}y_{\alpha}.
\]
We also denote $\langle f,y \rangle \coloneqq \rlf_y(f).$
For a matrix of polynomials $P$, the image $\rlf_y(P)$ is defined componentwise.
For a polynomial $q(x)\in \sR[x]_{2k}$, 
its $k$th order localizing vector and localizing matrix generated by the tms 
$y\in\sR^{\sN_{2k}^n}$ are
\[
\begin{gathered}
\mathscr V_q^{(2k)}[y]
:=\mathscr{R}_y\big(q\cdot [x]_{2k-\deg(q)}\big),\\
L_q^{(2k)}[y] = \rlf_y(q\cdot [x]_{\hat{k}}[x]_{\hat{k}}^T),\quad \hat{k} \coloneqq k-\lceil \deg(q)/2 \rceil.
\end{gathered}
\] 
When $q(x)=1$, $L_1^{(2k)}[y]$ is called the moment matrix, 
and it is denoted as
\[
  M_k[y] := L_1^{(2k)}[y].
\]
Moreover, for a matrix polynomial $Q\in\mc{S}[x]^{\ell}$, the $k$th localizing matrix $L_Q^{(2k)}[y]$ is a block matrix such that 
\[
(L_Q^{(2k)}[y])_{ij}
:=\rlf_y(Q_{ij}[x]_{\hat k}[x]_{\hat k}^T),
\quad
\hat k:=k-\lceil\deg(Q)/2\rceil.
\]
Moment and localizing moment matrices are useful for solving scalar and matrix polynomial optimization problems.
We refer to~\cite{Nie2023Book,Laurent2009Survey,lasserre2024moment,NieHuang2025FinteConvPMI} for more details. 

\subsection{KKT conditions and Lagrange multiplier expressions}
\label{sc:KKT_LME}
Consider the GNEP (\ref{eq:GNEP}). For each player $i\in[N]$, let
$\lmd_i=(\lmd_{i,1}\ddd\lmd_{i,m_i})$ be the vector of Lagrange multipliers.
The player's Lagrangian function is
\[
L_i(x,\lmd_i)\coloneqq f_i(x)-\sum_{j=1}^{m_i}\lmd_{i,j}g_{i,j}(x).
\]
The KKT conditions for the GNEP require that, for every $i\in[N]$,
\begin{equation}\label{def:critical}
\left\{
\begin{array}{c}
\nabla_{x_i}L_i(x,\lmd_i)=0,\quad
g_{i,j}(x)=0\quad(j\in\mc E_i),\\
\lmd_{i,j}g_{i,j}(x)=0\quad(j\in\mc I_i),\\
g_{i,j}(x)\ge0,\quad\lmd_{i,j}\ge0\quad(j\in\mc I_i).
\end{array}
\right.
\end{equation}
A feasible strategy tuple $x$ is called a KKT point if there exist multipliers
$\lmd=(\lmd_1\ddd\lmd_N)$ satisfying these conditions; $(x,\lmd)$ is called a KKT pair.
Under suitable constraint qualifications for each player's subproblem, every local GNE is a KKT point.
In particular, this holds for GNEPs with quasi-linear constraints.

{For each player $i$, define the active set $\mc A_i(x)$ and, for each index set $\mc A_i\subseteq[m_i]$ containing $\mc E_i$, the Jacobian $J_{i,\mc A_i}(x)$ by}
\begin{equation}\label{eq:Jacobian_x}
{\mc{A}}_i(x)\coloneqq\mc E_i\cup\{j\in\mc I_i:g_{i,j}(x)=0\},\qquad
{J_{i,\mc A_i}(x)}\coloneqq
{\big[\nabla_{x_i}g_{i,j}(x)^T\big]_{j\in\mc A_i}}.
\end{equation}
The linear independence constraint qualification (LICQ) holds for player $i$ at $x$
if the rows of ${J_{i,\mc A_i(x)}(x)}$ are linearly independent.

Lagrange multiplier expressions (LMEs) allow us to express the KKT conditions in the strategy variables.
At every KKT pair, for each $i\in[N]$, we have
\begin{equation}\label{eq:Clmd=gradf}
\begin{gathered}
G_i(x)\lmd_i=\hat f_i(x),\\
G_i(x)\coloneqq
\begin{bmatrix}
\begin{matrix}\nabla_{x_i}g_{i,1}(x)&\cdots&\nabla_{x_i}g_{i,m_i}(x)\end{matrix}\\
\operatorname{diag}(g_i(x))
\end{bmatrix},\qquad
\hat f_i(x)\coloneqq
\begin{bmatrix}\nabla_{x_i}f_i(x)\\0_{m_i}\end{bmatrix}.
\end{gathered}
\end{equation}
If none of the constraint polynomials $g_{i,j}$ is identically zero, then there exist a polynomial matrix $R_i(x)$ and a nonzero polynomial $q_i(x)$
such that $R_i(x)G_i(x)=q_i(x)I_{m_i}$ and $q_i(x)\ge 0$ on $X$.
This gives a \emph{rational LME}
\begin{equation}\label{eq:rLME}
\lmd_i=\lambda_i(x)=\frac{\tau_i(x)}{q_i(x)},\qquad
\tau_i(x)\coloneqq R_i(x)\hat f_i(x).
\end{equation}
When $G_i(x)$ has full column rank for all $x\in\mathbb C^n$, the constraining tuple is called nonsingular,
and a polynomial LME can be obtained with $q_i=1$; see~\cite{Nie2019LagExp}.

When rational LMEs exist, consider the following set
\begin{equation}\label{eq:rKKT}
\mathscr G_i\coloneqq
\left\{x\in\re^n\left|
\begin{array}{c}
q_i(x)\nabla_{x_i}f_i(x)-\sum_{j=1}^{m_i}\tau_{i,j}(x)\nabla_{x_i}g_{i,j}(x)=0,\\
g_{i,j}(x)=0\quad(j\in\mc E_i),\\
0\le g_{i,j}(x)\perp\tau_{i,j}(x)\ge0\quad(j\in\mc I_i)
\end{array}\right.\right\}.
\end{equation}
By (\ref{eq:rLME}), every KKT point belongs to $\bigcap_{i=1}^N\mathscr G_i$.
Conversely, if $x\in \bigcap_{i=1}^N\mathscr G_i$ and every $q_i(x) > 0$, then $x$ must be a KKT point.
For simplicity, we usually make the following assumption unless otherwise stated.
\begin{assumption}\label{as:rlme}
The LICQ holds for every player at every $x\in X$.
\end{assumption}
Under Assumption~\ref{as:rlme}, we can choose the rational LMEs with $q_i>0$ on $X$ for all $i$; see~\cite[Proposition~3.6]{NieTang2023ConvexGNE}.
In this case, we have
\[\mbox{$x$ satisfies the KKT condition} \quad \Longleftrightarrow \quad  x\in \bigcap_{i=1}^N \mathscr G_i.\]
Even when Assumption~\ref{as:rlme} does not hold, rational LMEs exist if none of the constraint polynomials $g_{i,j}$ is identically zero
(see~\cite[Lemma~3.5]{NieTang2023ConvexGNE}).
We remark that our approach developed in the following sections is still
applicable in this case, provided that points at which
$q_i(x)=0$ for some $i$ are treated separately; see the remark after Theorem~\ref{thm:HGNE-noenum}.

\subsection{Second-order optimality conditions}
\label{sc:KKT_SONC}
We review the second order optimality conditions of GNEPs.
{
For each player $i\in[N]$ and each index set $\mc{A}_i\subseteq[m_i]$
containing $\mc E_i$, define
\[
T_{i,\mc{A}_i}(x)\coloneqq\ker J_{i,\mc A_i}(x)=
\{v_i\in\re^{n_i}:\nabla_{x_i}g_{i,j}(x)^Tv_i=0
\text{ for all }j\in\mc{A}_i\}.
\]
Thus, $T_{i,\mc{A}_i}(x)$ is the nullspace of the Jacobian of
$g_{i,\mc{A}_i}:=(g_{ij})_{j\in\mc{A}_i}$ with respect to $x_i$.
For a feasible point $u$, we write
\[
T_i(u)\coloneqq T_{i,\mc{A}_i(u)}(u)=\ker J_{i,\mc A_i(u)}(u).
\]
}
At a local GNE $u$, let $\lmd_1 \ddd \lmd_N$ be its associated Lagrange multipliers.
Denote 
\[
W_i(x,\lambda_i)
\coloneqq \nabla^2_{x_i}L_i(x,\lambda_i).
\] 
If the LICQ holds for every player, then the associated KKT multipliers satisfy
\begin{equation}\label{def:sonc}
v_i^T{W_i(u,\lambda_i)}v_i\ge0
\quad\text{for all }v_i\in T_i(u),\quad i\in[N].
\end{equation}
We refer to (\ref{def:sonc}) as the second-order necessary optimality condition (SONC); see~\cite{Bertsekas2016NLP}.

A feasible tuple $u$ is called an {\it $H$-GNE} if there exist multipliers
$\lmd_1\ddd\lmd_N$ satisfying the KKT conditions and (\ref{def:sonc}) for every player.
Thus, under the above constraint qualifications, every local GNE is an $H$-GNE.
The converse need not hold.

For a KKT pair $(u,\lmd)$, the strict complementarity condition (SCC) is
\begin{equation}\label{def:scc}
\lmd_{i,j}>0\quad
(j\in{\mc{A}}_i(u)\cap\mc I_i,\ i\in[N]).
\end{equation}
If the SCC holds and, for every player, the following strict positivity condition holds,
\begin{equation}\label{def:sosc}
v_i^T\nabla^2_{x_i}L_i(u,\lmd_i)v_i>0
\quad\text{for all }v_i\in T_i(u)\setminus\{0\},\quad i\in[N],
\end{equation}
then each $u_i$ is a strict local minimizer of $\mbox{F}_i(u_{-i})$, so $u$ is a local GNE.
Condition (\ref{def:sosc}) is called the second-order sufficient optimality condition (SOSC);
see~\cite{Bertsekas2016NLP}.

For an individual polynomial optimization problem, a KKT point satisfying the SCC and SOSC must be an isolated (more specifically, strictly) local minimizer.
Interestingly, the analogous property does not necessarily hold for GNEPs, as such conditions cannot guarantee the isolatedness of GNEs.
\begin{example} \label{ex:gne_sosc_nonisolated}
Consider the following two-player GNEP:
	\begin{equation*}
		\left\{
		\begin{array}{rl}
			\Min_{x_1\in\sR} & \frac{1}{2}(x_1 - 2)^2 + \frac{1}{2}x_1x_2 \\
			\st & 1 - x_1 - x_2 \ge 0,
		\end{array}
		\right.
		\qquad
		\left\{
		\begin{array}{rl}
			\Min_{x_2\in\sR} & \frac{1}{2}(x_2 - 2)^2 + \frac{1}{2}x_1x_2 \\
			\st & 1 - x_1 - x_2 \ge 0.
		\end{array}
		\right.
	\end{equation*}
The KKT conditions for this GNEP are
\[
	x_1 + \frac{1}{2}x_2 - 2 + \lmd_1 = 0, \quad
	x_2 + \frac{1}{2}x_1 - 2 + \lmd_2 = 0,
\]
\[
	1 - x_1 - x_2 \ge 0, \quad \lmd_i \ge 0, \quad \lmd_i(1 - x_1 - x_2) = 0, \quad i = 1, 2.
\]
If $\lmd_1 = \lmd_2 = 0$, the stationarity equations yield $x_1 = x_2 = \frac{4}{3}$, which violates the constraint $1 - x_1 - x_2 \ge 0$. Hence, every GNE must satisfy $1 - x_1 - x_2 = 0$, and the corresponding Lagrange multipliers are given by
\[
	\lmd_1 = \frac{3}{2} - \frac{1}{2}x_1, \qquad \lmd_2 = 1 + \frac{1}{2}x_1.
\]
The nonnegativity conditions $\lmd_1 \ge 0$ and $\lmd_2 \ge 0$ yield the GNE set
\[
	\mathcal{S} = \{ (x_1,x_2)=(t, \, 1 - t) \in \sR^2 \mid -2 \le t \le 3 \}.
\]
For every $(x_1, x_2) \in \mathcal{S}$, the second-order derivative of each player's Lagrangian with respect to their own variable is $\nabla^2_{x_i} L_i(x, \lmd_i) = 1 > 0$, so the SOSC holds everywhere on $\mathcal{S}$. Moreover, for every $t \in (-2, 3)$, we have $\lmd_1 > 0$ and $\lmd_2 > 0$, which means that the SCC holds. Nevertheless, the GNE set $\mathcal{S}$ forms a line segment, and thus none of these GNEs are isolated.
\end{example}

\section{Solving GNEPs using the SONC}
\label{sect:gnep-sonc}
In this section, we consider GNEPs with quasi-linear constraints (\ref{eq:gij})
under Assumption~\ref{as:rlme}, except where indicated.
For each player $i$, write
\begin{equation}\label{eq:Ai}
\begin{aligned}
A_i&\coloneqq\begin{bmatrix}a_{i,1}&\cdots&a_{i,m_i}\end{bmatrix}^T,\\
b_i(x_{-i})&\coloneqq
\begin{bmatrix}b_{i,1}(x_{-i})&\cdots&b_{i,m_i}(x_{-i})\end{bmatrix}^T.
\end{aligned}
\end{equation}
The KKT and second-order optimality conditions are given in
Sections~\ref{sc:KKT_LME} and \ref{sc:KKT_SONC}.
Our aim is to represent the second-order conditions by polynomial matrix inequalities
and use them to compute $H$-GNEs and local GNEs.
The following example illustrates why the KKT conditions alone may leave infinitely
many candidates that are not local GNEs.
\begin{example}\label{ex:infi}
Consider the following two player GNEP:
\[
\begin{array}{cllcl}
\label{eq:>0}
\min\limits_{x_1\in\re^2} & -(x_{2,1}+\frac{1}{2})x_{1,1}^2-(x_{2,2}+1)x_{1,2}^2 & \vline & \min\limits_{x_2\in\re^2} & (x_{1,1}+x_{1,2}-1)(x_{2,1}-\frac{3}{2})^2x_{2,2}^2\\
\st     & 3- x_{1,1} - x_{1,2} - x_{2,1}- x_{2,2} = 0, & \vline & \st & x_{2,1}\ge 1,\ x_{2,2}\ge 1. \\
& x_{1,1}\ge0,\ x_{1,2}\ge 0 & \vline
\end{array}
\]
Suppose $u$ is a local GNE.
Then it must hold that $u_{1,1}+u_{1,2}=1$.
Otherwise, it holds $u_{1,1}+u_{1,2}-1<0$, which means either $(0,1)$ or $(1,1)$ (or both) 
is a feasible descent direction for the second player's optimization problem.
Furthermore, this implies that $u_2 = (1,1)$.
So for the first player's subproblem, we have either $u_1 = (1,0)$ or $u_1 = (0,1)$.
Indeed, this GNEP has two local GNEs, that 
\be\label{eq:localGNE} \begin{array}{l}
u_1 = (1,0),\quad u_2 = (1,1);\quad \mbox{or}\\
u_1 = (0,1),\quad u_2 = (1,1).
\end{array}\ee
The rational LMEs are
\be\label{eq:rLME_infi} \begin{array}{c}
\lmd_{1,1} = \frac{2(x_{2,1}+\frac{1}{2})x_{1,1}^2+2(x_{2,2}+1)x_{1,2}^2}{3-x_{2,1}-x_{2,2}},\\   
\lmd_{1,2} = -2(x_{2,1}+\frac{1}{2})x_{1,1} + \lmd_{1,1},\\
\lmd_{1,3} = -2(x_{2,2}+1)x_{1,2} + \lmd_{1,1};\\
\lmd_{2,1} = 2(x_{1,1}+x_{1,2}-1)(x_{2,1}-\frac{3}{2})x_{2,2}^2,  \\
\lmd_{2,2} = 2(x_{1,1}+x_{1,2}-1)(x_{2,1}-\frac{3}{2})^2x_{2,2}.
\end{array}  \ee
One may check that if a feasible point $x = (x_{1,1},x_{1,2},x_{2,1},x_{2,2})$ satisfies
\be\label{eq:kktpoints}
\begin{array}{lll}
x_{1,1}+x_{2,2} = x_{2,1} = \frac{3}{2}, &  x_{1,2} = 0,\quad  0\le x_{1,1}\le \frac{1}{2},& \mbox{or}\\
x_{1,2}+x_{2,2} = x_{2,1} = \frac{3}{2}, &  x_{1,1} = 0,\quad  0\le x_{1,2}\le \frac{1}{2},& \mbox{or}\\
4x_{1,1} = 2x_{1,2}(x_{2,2}+1), & x_{2,1}=\frac{3}{2},\quad x_{1,1}+x_{1,2}+x_{2,2} = \frac{3}{2},& \mbox{or}\\
x_{1,1} = \frac{4}{7},\quad x_{1,2} = \frac{3}{7}, &  x_{2,1} = x_{2,2} = 1,\\

\end{array}\ee
then $x$ is a KKT point that is not a local GNE, and there are infinitely many such KKT points.
\end{example}

\subsection{Characterization of $H$-GNEs}

For quasi-linear constraints, the SONC (\ref{def:sonc}) at a KKT point $u$ becomes
\be\label{eq:lin_sonc} v_i^T \nabla^2_{x_i} f_i(u)v_i \ge 0, \quad\forall v_i\in {T_{i,{\mc{A}}_i}(u)},\quad i\in[N]. \ee
{Here, ${\mc{A}}_i={\mc{A}_i(u)}$ is the active set defined in (\ref{eq:Jacobian_x}).
For quasi-linear constraints, $T_{i,{\mc{A}}_i}(x)$ does not depend on $x$.
For any index set ${\mc{A}}_i\subseteq[m_i]$ containing $\mc E_i$,
we have $T_{i,{\mc{A}}_i}(x)=\ker(A_{i,{\mc{A}}_i})$, where
$A_{i,{\mc{A}}_i}$ consists of the rows of $A_i$ indexed by ${\mc{A}}_i$.}
{For each such ${\mc{A}}_i$, let $\beta_1,\ldots,\beta_k$ be a basis of $T_{i,{\mc{A}}_i}(x)$,}
and let 
\be\label{eq:BiJ} 
B_{i,{\mc{A}}_i}\,:=\, 
 \left[\ \beta_1 \ \beta_2 \ \ldots \ \beta_k\ \right].  \ee
{For ${\mc{A}}_i={\mc{A}_i(u)}$, the SONC (\ref{eq:lin_sonc}) is equivalent to}
\be\label{eq:lgne-Hi}  
H_{i,{\mc{A}}_i}(x) \,:=\,  
B_{i,{\mc{A}}_i}^T \nabla^2_{x_i} f_i(x)B_{i,{\mc{A}}_i} \succeq 0. 
\ee 
This is because $u$ satisfies (\ref{eq:lin_sonc}) if and only if
\[  w^T H_{i,{\mc{A}}_i}(u) w \ge 0,\quad \forall w\in \re^k.\]
{For ${\mc{A}}_i={\mc{A}_i(u)}$, complementarity gives} 
\[ \lmd_{i,j}(u) = 0,\quad \forall j\notin {\mc{A}}_i.  \]
{For a given ${\mc{A}}_i\subseteq[m_i]$ containing $\mc{E}_i$, let}
\be\label{eq:HiJi} \mathscr{H}_{i,{\mc{A}}_i} \,:=\, \left\{ x\in\mathscr{G}_i \left| 
\begin{array}{c}
{g_{i,{\mc{A}}_i}(x)=0},\\
\lmd_{i,j}(x) = 0, \quad \forall j\notin {\mc{A}}_i,\\
H_{i,{\mc{A}}_i}(x)\succeq 0
\end{array}
\right.
\right\}.\ee
{Thus, if $u$ is an $H$-GNE, then $u\in\mathscr{H}_{i,{\mc{A}_i(u)}}$ for every $i$.}
Last, for each $i\in [N]$, denote 
\[ \mathscr{P}_i \coloneqq \{ \mc{A}_i \subseteq [m_i]  : \mc{E}_i\subseteq \mc{A}_i  \}.  \]

By the definition in Section~\ref{sc:KKT_SONC}, a KKT point $u$ is an $H$-GNE
if and only if (\ref{eq:lin_sonc}) holds for every player.
The following result characterizes $H$-GNEs using these matrix inequalities.
\begin{proposition}\label{pr:HGNE}
For the GNEP (\ref{eq:GNEP}) with quasi-linear constraints (\ref{eq:gij}), suppose Assumption~\ref{as:rlme} holds.
Then $u$ is an $H$-GNE if and only if there exist index sets ${\mc{A}}_i \in \mathscr{P}_i\ (i=1\ddd N)$ such that
\[ u\in \bigcap_{i=1}^N  \mathscr{H}_{i,{\mc{A}}_i}. \]
\end{proposition}
{
\begin{proof}
Suppose $u$ is an $H$-GNE. For each $i\in[N]$, let
\[
{\mc{A}}_i=\mc{E}_i\cup\{j\in\mc{I}_i:g_{i,j}(u)=0\}
\]
be the active set of $\mbox{F}_i(u_{-i})$ at $u_i$.
Under Assumption~\ref{as:rlme}, the KKT conditions imply
$u\in\mathscr{G}_i$ and $\lmd_{i,j}(u)=0$ for every
$j\notin{\mc{A}}_i$.
Moreover, the SONC (\ref{eq:lin_sonc}) gives
$H_{i,{\mc{A}}_i}(u)\succeq0$.
Thus, $u\in\mathscr{H}_{i,{\mc{A}}_i}$ for every $i\in[N]$.

Conversely, suppose there exist ${\mc{A}}_i\in\mathscr{P}_i$
such that $u\in\mathscr{H}_{i,{\mc{A}}_i}$ for every $i\in[N]$.
Since $\mathscr{H}_{i,{\mc{A}}_i}\subseteq\mathscr{G}_i$,
$u$ is a KKT point.
For each $i\in[N]$, denote the active set at $u_i$ by
\[
{\mc{A}_i(u)}=\mc{E}_i\cup\{j\in\mc{I}_i:g_{i,j}(u)=0\}.
\]
By the definition of $\mathscr{H}_{i,{\mc{A}}_i}$,
we have ${\mc{A}}_i\subseteq{\mc{A}_i(u)}$, and hence
\[
{T_i(u)}\subseteq{T_{i,{\mc{A}}_i}(u)}.
\]
For every $v_i\in{T_i(u)}$, there exists $w_i$
such that $v_i=B_{i,{\mc{A}}_i}w_i$.
It follows that
\[
v_i^T\nabla^2_{x_i}f_i(u)v_i
=w_i^TH_{i,{\mc{A}}_i}(u)w_i\ge0.
\]
Therefore, every player's SONC holds at $u$, and $u$ is an $H$-GNE.
\end{proof}
} 

By Proposition~\ref{pr:HGNE}, one may get local or $H$-GNEs by enumerating active sets.
However, when there are many inequality constraints, or the number of players is large, 
enumerating all ${\mc{A}}_i\in\mc{P}_i$ for all $i \in [N]$ is expensive.
For instance, the first player's subproblem in the GNEP of Example~\ref{ex:infi} 
has one equality constraint and two inequality constraints, and the second player's constraints consist of two inequalities.
Thus, there are $4\times 4=16$ candidate combinations of active sets to enumerate.

\subsection{A basic semialgebraic representation for $H$-GNEs}\label{sc:b-salg-HGNE}
{We study a basic semialgebraic characterization for $H$-GNEs.}
{For each $i\in[N]$ and ${\mc{A}}_i\in\mathscr{P}_i$, define}
\be \label{eq:eta_i} \eta_{i,{\mc{A}}_i}(x) \,:=\, 
\prod_{j\notin {\mc{A}}_i} g_{i,j}(x) \cdot H_{i,{\mc{A}}_i}(x).
\ee

\begin{theorem}\label{thm:HGNE-noenum}
For the GNEP (\ref{eq:GNEP}) with quasi-linear constraints (\ref{eq:gij}), suppose Assumption~\ref{as:rlme} holds.
Then $u$ is an $H$-GNE if and only if 
\be \label{eq:HGNEs} u\in \bigcap_{i=1}^{N}\mathscr{H}_i, \quad  
\mathscr{H}_i\coloneq \left\{ 
x\in \mathscr{G}_i \mid \eta_{i,{\mc{A}}_i}(x)\succeq 0,~
\forall {\mc{A}}_i\in\mathscr{P}_i
\right\}. \ee
{Moreover, if $u\in\bigcap_{i=1}^N\mathscr{H}_i$ and there exist index sets}
${\mc{A}}_1 \ddd {\mc{A}}_N$ such that every $ {\mc{A}}_i \in \mathscr{P}_i$, and
\be\label{eq:GNE_sosc}
  \eta_{i,{\mc{A}}_i}(u) \succ 0, \quad 
  \lambda_{i,j}(u) >0, \quad {\forall j\in{\mc{A}}_i\backslash\mc{E}_i,\quad i\in[N]}, 
\ee
then $u$ is a local GNE.

\end{theorem}
{
\begin{proof}
Suppose $u$ is an $H$-GNE. For each $i\in[N]$, let
${\mc{A}_i(u)}$ be the active set of $\mbox{F}_i(u_{-i})$ at $u_i$.
Then $u\in\mathscr{G}_i$.
For any ${\mc{A}}_i\in\mathscr{P}_i$, if
${\mc{A}_i(u)}\setminus{\mc{A}}_i\ne\emptyset$, there exists
$j\notin{\mc{A}}_i$ such that $g_{i,j}(u)=0$.
Thus, $\eta_{i,{\mc{A}}_i}(u)$ is the zero matrix.
Otherwise, ${\mc{A}_i(u)}\subseteq{\mc{A}}_i$, and hence
\[
{T_{i,{\mc{A}}_i}(u)}\subseteq{T_i(u)}.
\]
The SONC implies that $H_{i,{\mc{A}}_i}(u)\succeq0$.
Also, $g_{i,j}(u)>0$ for every $j\notin{\mc{A}}_i$, so
$\eta_{i,{\mc{A}}_i}(u)\succeq0$.
Therefore, $u\in\mathscr{H}_i$ for every $i\in[N]$.

Conversely, suppose $u\in\bigcap_{i=1}^N\mathscr{H}_i$.
Then $u$ is a KKT point. For each $i\in[N]$, let
${\mc{A}_i(u)}$ be the active set at $u_i$.
Since $g_{i,j}(u)>0$ for every $j\notin{\mc{A}_i(u)}$,
we have
\[
\eta_{i,{\mc{A}_i(u)}}(u)
=\prod_{j\notin{\mc{A}_i(u)}}g_{i,j}(u)
\cdot H_{i,{\mc{A}_i(u)}}(u)\succeq0.
\]
Here and below, an empty product equals one.
It follows that $H_{i,{\mc{A}_i(u)}}(u)\succeq0$.
Thus, the SONC holds for every player, and $u$ is an $H$-GNE.

Finally, suppose that the additional conditions in
\eqref{eq:GNE_sosc} hold. Fix $i\in[N]$.
By complementarity, $\lmd_{i,j}(u)>0$ implies $g_{i,j}(u)=0$,
so ${\mc{A}}_i\subseteq{\mc{A}_i(u)}$.
For any critical direction $v_i$ of $\mbox{F}_i(u_{-i})$ at $u_i$,
we have
\[
A_{i,\mc{E}_i}v_i=0,\quad
 a_{i,j}^Tv_i\ge0\ (j\in{\mc{A}_i(u)}\setminus\mc{E}_i),
\quad \nabla_{x_i}f_i(u)^Tv_i=0.
\]
The KKT conditions give
\[
0=\nabla_{x_i}f_i(u)^Tv_i
=\sum_{j\in{\mc{A}_i(u)}\setminus\mc{E}_i}
\lmd_{i,j}(u)a_{i,j}^Tv_i.
\]
All terms are nonnegative. Hence $a_{i,j}^Tv_i=0$ for $\lambda_{i,j}>0$
($j\in{\mc{A}}_i\setminus\mc{E}_i$) as in \eqref{eq:GNE_sosc}, 
and $v_i\in{T_{i,{\mc{A}}_i}(u)}$.
If this kernel is $\{0\}$, there is no nonzero critical direction.
Otherwise, the positive definiteness of $\eta_{i,{\mc{A}}_i}(u)$
and the nonnegativity of $g_{i,j}(u)$ imply
$H_{i,{\mc{A}}_i}(u)\succ0$.
Thus, for every nonzero critical direction $v_i$, writing
$v_i=B_{i,{\mc{A}}_i}w_i$ gives
\[
v_i^T\nabla^2_{x_i}f_i(u)v_i
=w_i^TH_{i,{\mc{A}}_i}(u)w_i>0.
\]
Since the constraints are quasi-linear, the Lagrangian Hessian
with respect to $x_i$ equals $\nabla^2_{x_i}f_i(u)$.
Therefore, the second order sufficient conditions hold,
and $u_i$ is a strict local minimizer of $\mbox{F}_i(u_{-i})$.
This holds for every $i\in[N]$, so $u$ is a local GNE.
\end{proof}
}
\begin{remark}\label{rmk:noLICQ}
{Even if Assumption~\ref{as:rlme} does not hold, $\bigcap_{i=1}^N\mathscr H_i$ contains all $H$-GNEs.
Indeed, the PMIs in \eqref{eq:HGNEs} are independent of the multipliers and, as shown in the proof of Theorem~\ref{thm:HGNE-noenum}, characterize the SONC at any KKT point.
Thus, for $u\in\bigcap_{i=1}^N\mathscr H_i$, if every $q_i(u) >0$, then $u$ must be an $H$-GNE.
Even when $q_i(u)=0$ for some $i$, we only need to check the original KKT conditions \eqref{def:critical} for such players to determine whether $u$ is an $H$-GNE.
In particular, if every $q_i$ is positive on $\bigcap_{i=1}^N\mathscr H_i$, then this intersection is exactly the set of $H$-GNEs, even if some $q_i$ vanishes at a KKT point outside it, as in Example~\ref{eq:badkktgoodsonc}.}
\end{remark}
\begin{example}\label{eq:badkktgoodsonc}
Consider the GNEP in Example~\ref{ex:infi}.
The index sets are
\[
\mathscr{P}_1 = \{ \{1\},\{1,2\},\{1,3\},\{1,2,3\} \}, \quad  
\mathscr{P}_2 = \{ \emptyset,\{1\},\{2\},\{1,2\}  \}. 
\]
For $\mc A_1\ne\{1\}$ in $\mathscr P_1$ and for $\mc A_2=\{1,2\}$, the corresponding kernels are trivial, so the associated PMIs hold automatically.
For other choices of $i$ and ${\mc{A}}_i$, we have
\[
\begin{gathered}
\eta_{1,\{1\}}(x) = -\frac{1}{2}x_{1,1}x_{1,2}(2x_{2,1}+2x_{2,2}+3),\\
\eta_{2,\emptyset }(x) = 2(x_{2,1}-1)(x_{2,2}-1)(x_{1,1}+x_{1,2}-1)
\left[\begin{array}{@{}cc@{}}
x_{2,2}^2 & 2x_{2,2}(x_{2,1}-\frac{3}{2}) \\
2x_{2,2}(x_{2,1}-\frac{3}{2}) & (x_{2,1}-\frac{3}{2})^2 
\end{array}  
\right],\\
\eta_{2,\{1\} }(x) = 2(x_{2,2}-1)(x_{1,1}+x_{1,2}-1)(x_{2,1}-\frac{3}{2})^2,\\
\eta_{2,\{2\} }(x) = 2(x_{2,1}-1)(x_{1,1}+x_{1,2}-1)x_{2,2}^2.
\end{gathered}
\]
Now let $x\in\mathscr H_1\cap\mathscr H_2$. Since $x_{2,1}\ge 1$ and $x_{2,2}\ge 1$,
the PMI $\eta_{1,\{1\}}(x)\succeq 0$ forces $x_{1,1}x_{1,2} = 0$.
By feasibility, $x_{1,1}+x_{1,2}-1=2-x_{2,1}-x_{2,2}\le 0$.
If the inequality is strict, then $\eta_{2,\{2\}}(x)\ge 0$ would imply $x_{2,1}=1$ and hence $x_{2,2}>1$.
This forces $\eta_{2,\{1\}}(x)<0$, a contradiction.
Thus $x_{1,1}+x_{1,2}=1$ and $x_{2,1}=x_{2,2}=1$.
In particular, the denominator $3-x_{2,1}-x_{2,2}$ of the rational LMEs in \eqref{eq:rLME_infi} equals $1$ for all $x\in \mathscr H_1\cap\mathscr H_2$, so $\mathscr H_1\cap\mathscr H_2$ is exactly the set of all $H$-GNEs.
Since $x_{1,1}x_{1,2}=0$ and both points in \eqref{eq:localGNE} satisfy the KKT conditions and the above PMIs,
these two local GNEs are the only $H$-GNEs.
\end{example}

\subsection{Computing local GNEs}

The sets $\mathscr{G}_i$ and $\mathscr{H}_i$ are basic semialgebraic sets 
given by \eqref{eq:rKKT} and \eqref{eq:HGNEs}.
Thus, we may find a $H$-GNE by solving the following polynomial optimization problem with PMIs with a given generic positive definite $(n+1)\times (n+1)$ matrix $\Theta$:
\be \label{opt:min-noenum-HGNE-first}
		\left\{
		\begin{array}{rl}
			\Min_{x} & [x]_1^{\T}\Theta[x]_1 \\
			\st & x \in \bigcap\limits_{i=1}^{N}\mathscr{H}_i.
		\end{array}
		\right.
\ee
Let $u$ be the minimizer of (\ref{opt:min-noenum-HGNE-first}).
Then, $u$ must be an $H$-GNE, by Theorem~\ref{thm:HGNE-noenum}.
To determine whether $u$ is a local GNE, we may check whether $u_i$ is a local minimizer of $\mathrm{F}_i(u_{-i})$ for every $i\in[N]$.
This can be done by applying the SOSC as in Theorem~\ref{thm:HGNE-noenum} or solving each player's subproblem.
More details about how to verify the local optimality for $H$-GNEs are given in Appendix~\ref{sc:verify}.

Moreover, we may compute more $H$-GNEs.
For the computed $H$-GNE $u$, we solve the following maximization problem with a given scalar $\delta > 0$ (e.g., $\delta = 0.5$):
\be \label{opt:max-noenum-HGNE-check-delta}
\left\{
\begin{array}{cl}
	\Max_{x\in\re^n} & [x]_1^{\T}\Theta[x]_1 \\
	\st & x \in \bigcap\limits_{i=1}^{N}\mathscr{H}_i, \quad 
	[x]_1^{\T}\Theta[x]_1 \leq [u]_1^{\T}\Theta[u]_1 + \delta.
\end{array}
\right.
\ee
If the maximum value of (\ref{opt:max-noenum-HGNE-check-delta}) is bigger than $[u]_1^{\T}\Theta[u]_1$, then we shrink the value of $\delta$ (e.g., by updating $\delta \coloneqq  \delta /2 $), and solve (\ref{opt:max-noenum-HGNE-check-delta}) again until its optimal value equals $[u]_1^{\T}\Theta[u]_1$.
If otherwise, that the maximum value of (\ref{opt:max-noenum-HGNE-check-delta}) is not bigger than $[u]_1^{\T}\Theta[u]_1$, then there does not exist another $H$-GNE $x$ such that
\[ [u]_1^{\T}\Theta[u]_1 < [x]_1^{\T}\Theta[x]_1 \leq [u]_1^{\T}\Theta[u]_1 + \delta .\] 
When $u$ is an isolated $H$-GNE (this is the generic case since the generic GNEPs only have finitely many KKT points~\cite{NieTang2022DegreeGNE}), the above implies there is no $H$-GNE $x$ other than $u$ satisfying $[u]_1^{\T}\Theta[u]_1 \le [x]_1^{\T}\Theta[x]_1 \leq [u]_1^{\T}\Theta[u]_1 + \delta$.
Therefore, we may proceed and compute the next $H$-GNE by solving
\be \label{opt:min-noenum-HGNE-more}
\left\{
\begin{array}{cl}
	\Min_{x\in\re^n} & [x]_1^{\T}\Theta[x]_1 \\
	\st & x \in \bigcap\limits_{i=1}^{N}\mathscr{H}_i, \quad 
	[x]_1^{\T}\Theta[x]_1 \geq [u]_1^{\T}\Theta[u]_1 + \delta.
\end{array}
\right.
\ee
In summary, we propose the following algorithm for computing $H$-GNEs and local GNEs.

\begin{algorithm} \label{alg:HGNE-localgne}
For the GNEP \eqref{eq:GNEP} with quasi-linear constraints (\ref{eq:gij}), initialize
the $H$-GNE set $\mc{U}:= \emptyset$ and the local GNE set $\mc{S}:= \emptyset$. 
Choose a positive scalar $\delta_0$ and a generic $(n+1)\times (n+1)$ positive definite matrix $R$, and let $\Theta\coloneqq R^TR$.
	
	\begin{enumerate}
		\item [\it Step 1] 
		For each $i\in[N]$ and for every ${\mc{A}}_i \in \mathscr{P}_i$, 
		formulate the polynomial matrix $\eta_{i,\mc{A}_i}(x)$ as in (\ref{eq:eta_i}) and the feasible set $\mathscr{H}_i$  as in \eqref{eq:HGNEs}.
		
		\item [\it Step 2]
		Solve the MPO (\ref{opt:min-noenum-HGNE-first}) if $\mc{U}=\emptyset$,
		or solve the MPO (\ref{opt:min-noenum-HGNE-more}) otherwise. If it is infeasible, then go to Step~5; otherwise, let $\mc{V}$ be the set of minimizers, update $\mc{U}\coloneqq \mc{U}\cup \mc{V}$, and let $\delta = \delta_0$, then go to the next step.

		\item [\it Step 3]
		Solve the MPO (\ref{opt:max-noenum-HGNE-check-delta}) for the maximum value $\Theta^{\delta}$.
		
		\item [\it Step 4]
		If $\Theta^{\delta} > [u]_1^T\Theta[u]_1$ for any $u\in \mc{V}$, 
		let $\delta\coloneqq \delta/2$ and go back to Step 3;
		otherwise, go back to Step 2.
		
		\item [\it Step 5]
		For each $u \in \mc{U}$, check whether $u_i$ is a local minimizer of $\mbox{F}_i(u_{-i})$ for every $i=1\ddd N$,
		and update $\mc{S}\coloneq \mc{S}\cup \{u\}$ if it is a local GNE.
		
	\end{enumerate}
\end{algorithm}

\begin{remark}\label{rmk:gnep}
\begin{itemize}
	\item [(i)] In Steps~3 and 4 of Algorithm~\ref{alg:HGNE-localgne}, if $u$ is not an isolated $H$-GNE, then it is possible that $\Theta^{\delta} \le [u]_1^T\Theta[u]_1$ cannot be satisfied for a quite small value of $\delta$, say, $\delta < 10^{-6}$.
	In these cases, there may exist numerical issue for computing the next $H$-GNE.
	However, one may skip to Step~5 and check if each computed $H$-GNE is a local GNE or not.
	
	\item [(ii)] In~\cite{NieTang2024GNE-Quasilinear}, a partial LME approach is proposed to solve GNEPs with quasi-linear constraints.
	The main focus of~\cite{NieTang2024GNE-Quasilinear} is to introduce \emph{partial LMEs}, a new type of expressions for Lagrange multipliers that are useful when there is no convenient LMEs are available, e.g., when $m_i$ is much bigger than $n_i$.
	In contrast, this work assumes that LMEs are available and mainly focuses on exploiting the second order conditions to get tighter approximations for the set of local GNEs.
	By exploiting the second order conditions, this new method typically requires solving fewer polynomial optimization problems to find solutions to the GNEP.
	Particularly, under the assumptions of the following theorem, our method is guaranteed to find all $H$-GNEs whenever there are finitely many of them, even if there are infinitely many KKT points.
	This may be difficult if we merely use the first order optimality conditions;
	see numerical experiments in Section~\ref{sect:numerical}.

	\item [(iii)] Even if Assumption~\ref{as:rlme} does not hold, one may still apply Algorithm~\ref{alg:HGNE-localgne} for finding local GNEs.
	In this case, one needs to additionally check the KKT conditions for those players with $q_i(u)=0$ as explained in Remark~\ref{rmk:noLICQ}.
\end{itemize}
\end{remark}

We summarize this section by the following result, which can be shown by using Theorem~\ref{thm:HGNE-noenum} and following the same idea for the proof of Proposition~4.3 in \cite{NieTang2024GNE-Quasilinear}.
We omit the proof for cleanness.
\begin{theorem}
\label{prop:iso_u}
For the GNEP (\ref{eq:GNEP}) with quasi-linear constraints (\ref{eq:gij}),
suppose Assumption~\ref{as:rlme} holds.
Then, the following properties hold for Algorithm~\ref{alg:HGNE-localgne}:

\begin{itemize}

\item [(i)]
If the MPO in Step~2 is infeasible, then $\mc{U}$ (possibly empty) gives the set of all $H$-GNEs.

\item [(ii)]
In Step~4, if $u$ is an isolated $H$-GNE and $\Theta$ is a generic positive definite $(n+1)\times (n+1)$ matrix, then there exists $\delta > 0$ such that ${\Theta^{\delta} = [u]_1^T\Theta [u]_1}$.

\item [(iii)]
If $\Theta$ is a generic positive definite $(n+1)\times (n+1)$ matrix and the GNEP has finitely many $H$-GNEs, then Algorithm~\ref{alg:HGNE-localgne} can find all of them.

\end{itemize}
\end{theorem}
As shown in~\cite{NieTang2022DegreeGNE}, GNEPs given by generic polynomials have finitely many KKT points and hence finitely many $H$-GNEs.
Thus, Theorem~\ref{prop:iso_u} (iii) implies that all $H$-GNEs can be computed when the GNEP and the matrix $\Theta$ are generic.

\section{GNEP with Nonlinear Constraints}
\label{sc:GNEP_nonlinear}
We extend our approach to GNEPs where some players have nonlinear constraints.
Throughout the context, we say the constraint is nonlinear if it is not quasi-linear.
The main challenge here now is that the Jacobian of $g_i$ in $x_i$ is a polynomial matrix.
Its kernel typically depends on $x$ and cannot be represented by the column
space of a fixed constant matrix.
Therefore, the representation (\ref{eq:lgne-Hi}) and (\ref{eq:HiJi}) for $H$-GNEs are no longer available in this case.
To this aim, we consider the following assumption:
\begin{assumption}\label{as:nonlinear_P}
For every $i= 1\ddd N$, either one (possibly both) of the following two conditions hold:
\begin{itemize}
\item[(i)] The constraining tuple $g_i$ is quasi-linear in $(\xpi,\xmi)$; or 
\item[(ii)] $F_i$ only has one constraint, i.e., $m_i = 1$.
\end{itemize}
\end{assumption}
\begin{remark}
The second item in the above can be weakened to: for any KKT point $u$ and for every $i = 1\ddd N$, there is at most one constraint being active, i.e., $|\mc{A}_i(u)| \le 1$.
Nonetheless, we still use item~(ii) in the assumption in the following, for the simplicity of our discussion.
An exposition for the case that $m_i > 1$ but $|\mc{A}_i(u)| \le 1$ for every KKT point $u$ is given in Example~\ref{ex:coupled_gnep_annular}.
\end{remark}
We study how to exploit the second-order optimality condition under Assumption~\ref{as:nonlinear_P} (ii).
For fixed $i$, suppose $m_i=1$ and write $g_i=g_{i,1}$.
Recall that $e_j$ denotes the $j$th standard basis vector of $\re^{n_i}$.
Let
\[
Q_i^{(1)}(x)\coloneqq
\Big[v_{j,k}(x)
\Big]_{1\le j<k\le n_i},\quad v_{j,k}(x) \coloneqq (e_je_k^T-e_ke_j^T)\nabla_{x_i}g_i(x) \in \re^{n_i}.
\]
\[
Q_i^{(2)}(x)\coloneqq \|\nabla_{x_i}g_i(x)\|^2 I_{n_i}
-\nabla_{x_i}g_i(x)\nabla_{x_i}g_i(x)^T.
\]
Let $C_i\coloneqq n_i(n_i-1)/2$. Then
\begin{equation}\label{eq:Qi_size}
Q_i^{(1)}\in\re[x]^{n_i\times C_i},\qquad
Q_i^{(2)}\in\re[x]^{n_i\times n_i}.
\end{equation}
If $n_i\ge2$ and $\nabla_{x_i}g_i$ is not identically zero, then
\[
\deg Q_i^{(1)}=\deg(\nabla_{x_i}g_i),\qquad
\deg Q_i^{(2)}=2\deg(\nabla_{x_i}g_i).
\]
The following result follows immediately.
\begin{proposition}\label{pr:single_constraint_span}
Fix $i\in[N]$ and suppose $m_i=1$.
Assume that $\nabla_{x_i}g_i(u)\ne0$ at every KKT point $u$
where the constraint is active.
Then, for every KKT point $u$ such that $g_i(u) = 0$, it holds
\begin{equation}\label{eq:single_constraint_P}
\operatorname{col}(Q_i^{(1)}(u)) = \operatorname{col}(Q_i^{(2)}(u))=T_i(u).
\end{equation}
\end{proposition}
\begin{proof}
By definition, one may check that
\[
Q_i^{(1)}(x)^T\nabla_{x_i}g_i(x)=\mathbf{0}_{C_i},\qquad
Q_i^{(2)}(x)^T\nabla_{x_i}g_i(x)=\mathbf{0}_{n_i}.
\]
Thus, for every $x\in\re^n$,
\[
\operatorname{col}Q_i^{(s)}(x)\subseteq T_{i}(x),\qquad s=1,2.
\]
If $\nabla_{x_i}g_i(u)\ne\mathbf{0}_{n_i}$, then it is clear that
\[
\operatorname{rank}Q_i^{(1)}(u)=\operatorname{rank}Q_i^{(2)}(u)=n_i-1.
\]
On the other hand, $\nabla_{x_i}g_i(u)\ne\mathbf{0}_{n_i}$ also implies that
\[\dim \, T_{i}(u) = n_i-1. \]
Therefore, we have
\[
\operatorname{col}(Q_i^{(1)}(u))=\operatorname{col}(Q_i^{(2)}(u))=T_{i}(u).
\]
\end{proof}
{
\begin{remark}
The columns of $Q_i^{(s)}(u)$ need not be linearly independent.
Thus, even when
\[
v_i^T W_i(u,\lmd_i(u))v_i>0,
\quad\forall v_i\in T_i(u)\setminus\{0\},
\]
the matrix $Q_i^{(s)}(u)^T W_i(u,\lmd_i(u))Q_i^{(s)}(u)$
need not be positive definite.
Indeed, if $Q_i^{(s)}(u)$ has linearly dependent columns,
this matrix is singular.
Nonetheless, for a given KKT point $u$, we can compute a matrix $B_i(u)$
whose columns form a basis of $T_i(u)$.
The above strict positivity condition is equivalent to
\be\label{eq:sosc_GNE_nonlinear}
B_i(u)^T W_i(u,\lmd_i(u))B_i(u)\succ0.
\ee
Together with the SCC, this verifies the local optimality of $u_i$
for $\mbox{F}_i(u_{-i})$.
Thus, the same verification applies to both quasi-linear and nonlinear constraints.
\end{remark}
}
Proposition~\ref{pr:single_constraint_span} implies that when $m_i = 1$ and $\nabla_{x_i}g_i(u)\ne0$ at $u$, then the SONC can be fully characterized by PMIs.
If $g_i$ is active at $u$, then the SONC (\ref{def:sonc}) is equivalent to 
\[	Q_i^{(j)}(u)^T W_i(u,\lmd_i(u))Q_i^{(j)}(u) \succeq 0. 	\] 
In the above, $j$ can be either $1$ or $2$.
If $g_i$ is not active, then the SONC reduces to $W_i(u,\lmd_i(u)) \succeq 0 $ since $m_i = 1$.

Suppose Assumption~\ref{as:nonlinear_P} holds.
Let $\mc{N}$ be the set of players that have nonlinear constraints.
Then $m_i = 1$ for each $ i \in \mc{N}$.
For either choice of $Q_i(x) = Q_i^{(1)}(x)$ or $Q_i(x) = Q_i^{(2)}(x)$, let 
\be\label{eq:hatH_nonlinear}
\begin{gathered}
\hat{H}_{i,0}(x)\coloneqq  g_i(x) \nabla^2_{x_i}f_i(x), \\
\hat{H}_{i,1}(x)\coloneqq  q_i(x)Q^T_{i}(x) W_i(x,\lmd_i(x)){Q_i(x)}. 
\end{gathered}\ee
Then both $\hat{H}_{i,0}(x)$ and $\hat{H}_{i,1}(x)$ are psd at every $H$-GNE.
For $i \in \mc{N}$, we define
\be \label{eq:Hi_nonlinear}
\mathscr{H}_i\coloneq \left\{ 
x\in \mathscr{G}_i \left| \hat{H}_{i,0}(x) \succeq 0,\ \hat{H}_{i,1}(x) \succeq 0
\right.
\right\}.
\ee
\begin{theorem}\label{thm:HGNE-noenum-nonlinear}
For the GNEP (\ref{eq:GNEP}), suppose Assumptions~\ref{as:rlme} and \ref{as:nonlinear_P} hold.
Denote by $\mc{N}$ the set of players that have nonlinear constraints.
We define $\mathscr{H}_i$ as in (\ref{eq:Hi_nonlinear}) for $i\in \mc{N}$, and define it as in (\ref{eq:HGNEs}) for $i\notin \mc{N}$.
Then $u$ is an $H$-GNE if and only if 
\be \label{eq:HGNEs_nonlinear} u\in \bigcap_{i=1}^{N}\mathscr{H}_i. \ee
\end{theorem}
{
\begin{proof}
{For $i\in\mc N$, Assumption~\ref{as:rlme} implies that
$\nabla_{x_i}g_i(u)\ne0$ whenever $u\in X$ and $g_i(u)=0$.}
Then the conclusion can be shown in a similar way to Theorem~\ref{thm:HGNE-noenum}.
\end{proof}
}
\begin{remark}\label{rmk:noLICQ-nonlinear}
If Assumption~\ref{as:rlme} fails, we can still determine whether $u\in\bigcap_{i=1}^N\mathscr H_i$ is an $H$-GNE by checking the KKT conditions and the SONC at $u$ for each player $i$ with $q_i(u)=0$.
See Remark~\ref{rmk:noLICQ} and we omit the details here for neatness.
\end{remark}

{For GNEPs of polynomials satisfying Assumptions~\ref{as:rlme}
and~\ref{as:nonlinear_P}, Theorem~\ref{thm:HGNE-noenum-nonlinear}
implies that Algorithm~\ref{alg:HGNE-localgne} can also be applied
with the sets $\mathscr H_i$ defined as in the theorem.
The computed $H$-GNEs can be checked for local optimality
by Algorithm~\ref{alg:check}.}
\begin{theorem}\label{tm:nonlinear_iso}
Under the same assumptions as in Theorem~\ref{thm:HGNE-noenum-nonlinear}, let $\mathscr{H}_i$ be given as in (\ref{eq:Hi_nonlinear}) for $i\in \mc{N}$, and define $\mathscr{H}_i$ as in (\ref{eq:HGNEs}) for $i\notin \mc{N}$.
Then, all conclusions in Theorem~\ref{prop:iso_u} hold.
\end{theorem}

To conclude this section, we present a result that implies the SOSC holds for every $H$-GNE when the GNEP is defined by generic polynomials. 
We remark that this result does \emph{not} require Assumptions~\ref{as:rlme} or \ref{as:nonlinear_P}.
Let $d_{i,0,k}$ (resp., $d_{i,j,k}$) be the degree of $f_i$ (resp., $g_{i,j}$) in the variable block $x_k$. The multi-degrees
\be \label{deg:dij}
\bfd_{i,0} \,\coloneqq\, (d_{i,0,1},\dots,d_{i,0,N}), \quad
\bfd_{i,j} \,\coloneqq\, (d_{i,j,1},\dots,d_{i,j,N})
\ee
are the multi-degrees of $f_i$ and $g_{i,j}$, respectively.
The proof of the following theorem is given in the appendix.
\begin{theorem}\label{thm:zariski_open}
Consider the GNEP (\ref{eq:GNEP}), and let $\bfd_{i,0},\bfd_{i,j}$ be the multi-degrees given as in (\ref{deg:dij}).
Assume that $d_{i,0,i}\ge 1$ and $d_{i,j,i}\ge 1$ for all $j\in[m_i]$ and $i\in[N]$.
For every choice of $N$, $n_i$, $m_i$, $\bfd_{i,0}$ and $\bfd_{i,j}$, there exists a proper Zariski closed subset $\mathscr{Z}$ of the coefficient space of the polynomials $f_i$ and $g_{i,j}$ such that, whenever the coefficient parameters of the GNEP do not belong to $\mathscr{Z}$, the following statements hold:
\begin{itemize}
\item [(i)] The LICQ holds at every FJ point of the GNEP. Consequently, every FJ point, and in particular every GNE, is a KKT point;
\item [(ii)] The SCC holds at every KKT point of the GNEP;
\item [(iii)] If $d_{i,0,i}\ge 2$ for each $i=1\ddd N$, then the SOSC holds at every $H$-GNE of the GNEP.
\end{itemize}
\end{theorem}

\section{Solving matrix polynomial optimization problems}
\label{sect:solve-pop-pmi}

We review the matrix Moment-SOS hierarchy of semidefinite relaxations for solving the MPOs in Algorithm \ref{alg:HGNE-localgne}.
We consider the general MPO in the following form:
\be \label{opt:gpop-pmi}
\left\{ \begin{array}{lcl}
	\theta^* = & \Min_{x\in \re^n} & \theta(x)\\
	& \st & \phi(x) = 0~(\phi \in \Phi), \\
	&     & \psi(x) \ge 0~(\psi \in \Psi), \\
	&     & \omega(x) \succeq 0~(\omega \in \Omega),
\end{array}
\right.
\ee
where $\Phi$ and $\Psi$ are the tuple of equality and 
inequality constraints, and 
$\Omega$ is the tuple of polynomial matrices that gives the PMIs.
Let 
\be\label{eq:k0}
k_0 := \ceil{\frac{1}{2}\max\left\{ 1,~
	\deg\big( \phi(x) \big)_{\phi \in \Phi},~
	\deg\big( \psi(x) \big)_{\psi \in \Psi}, ~
	\deg\big (\omega(x) \big)_{\omega \in \Omega}
	\right\}}.
\ee
We refer to Section~\ref{sect:prelim} for the notion of moment and localizing matrices, ideals, and quadratic modules.
Let $k$ be an integer such that $k\ge k_0$.
The $k$th order matrix moment relaxation of problem \eqref{opt:gpop-pmi} is
\be \label{opt:gpop-pmi-momrelax}
\left\{ \begin{array}{lcl}
	\theta_k^{mom} := & \Min_{y} & \left< \theta,y \right> \\
	& \st & y\in \re^{\N^{n}_{2k}},\quad y_0 = 1, \ M_k[y] \succeq 0,  \ \mathscr{V}_{\phi}^{(2k)}[y]= 0~(\phi \in \Phi),\\
	& & L_{\psi}^{(2k)}[y] \succeq 0~(\psi \in \Psi), \ L_{\omega}^{(2k)}[y] \succeq 0~(\omega \in \Omega).
\end{array}
\right.
\ee
Its dual problem is the $k$th order matrix SOS relaxation:
\be \label{opt:gpop-pmi-sosrelax}
\left\{ \begin{array}{lcl}
	\theta_k^{sos} := & \Max & \gamma \\
	& \st & \theta - \gamma \in \iq[\Phi, \Psi, \Omega]_{2k}.
\end{array}
\right.
\ee
The (\ref{opt:gpop-pmi-momrelax})-(\ref{opt:gpop-pmi-sosrelax}) is a primal-dual pair of semidefinite programs.
For any feasible point $u$ of (\ref{opt:gpop-pmi}), it is clear that $[u]_{2k}$ is feasible for (\ref{opt:gpop-pmi-momrelax}), while $\theta(u) = \left< \theta,[u]_{2k} \right>$.
Problem \eqref{opt:gpop-pmi-momrelax}
is a relaxation of problem \eqref{opt:gpop-pmi}, 
so it follows from the weak duality that $\theta_k^{sos} \le\theta_k^{mom} \le \theta^*$ for every $k$.
When the relaxation order $k$ increases, 
$\theta_k^{sos}$ and $\theta_k^{mom}$ give increasing sequences of lower bounds for $\theta^*$.
As shown in~\cite[Theorem~10.4.1]{Nie2023Book}, if (\ref{opt:gpop-pmi}) is feasible and $\iq[\Phi, \Psi, \Omega]$ satisfies the archimedean condition, then 
\[ \lim_{k\to\infty}\theta_k^{sos} = \lim_{k\to\infty}\theta_k^{mom} = \theta^* .\]

Suppose that $y^*$ is a minimizer of \eqref{opt:gpop-pmi-momrelax},
if there exists an integer $t \in [k_0,k]$ such that 
\be \label{cndt:ft}
r = \rank\, M_{t}[y^*]  = \rank M_{t-k_0}[y^*].
\ee
This is called the flat truncation condition~\cite{Nie2013FlatTruncation}.
When flat truncation holds, the $k$th order matrix moment relaxation is tight, i.e., $\theta_k^{mom}= \theta^*$,
and one may get $r$ global minimizers of (\ref{opt:gpop-pmi}) using the method in~\cite{Henrion2005ExtractSolutions}.

The following algorithm is given for solving the polynomial problem 
\eqref{opt:gpop-pmi}.

\begin{algorithm} \label{alg:solve-gpop-pmi}
	For the MPO (\ref{opt:gpop-pmi}), let $k_0$ be the degree given in (\ref{eq:k0}), and initial $k\coloneqq k_0$. Then, do the following:
	\begin{enumerate}

		\item[\it Step 1]
		Solve the matrix moment relaxation \eqref{opt:gpop-pmi-momrelax}.
		If it is infeasible, output the infeasibility of (\ref{opt:gpop-pmi}) and stop.
		Otherwise, solve it for minimizer $y^*$, and let $t \coloneqq k_0$.
		
		\item[\it Step 2]
		Check if the flat truncation condition (\ref{cndt:ft}) holds or not.
		If it holds, then extract and output $r$ global minimizers for (\ref{opt:gpop-pmi}) and stop;
		otherwise, go to Step 3.
		
		\item[\it Step 3]
		If $t<k$, let $t:=t+1$ and go back to Step 2. 
		Otherwise, let $k:=k+1$ and go back to Step 1.
	\end{enumerate}
\end{algorithm}

\begin{theorem} \label{thm:gpop-pmi-convergence}
	Suppose $\iq[\Phi, \Psi, \Omega]$ is Archimedean. We have
	\begin{enumerate}
		\item 
		The problem \eqref{opt:gpop-pmi} is infeasible if and only if 
		the problem \eqref{opt:gpop-pmi-momrelax} is infeasible 
		for $k$ big enough.
		
		\item 
		For every $k$, let $y^{(k)}$ be the minimizer of (\ref{opt:gpop-pmi-momrelax}), and let $u^{(k)} \coloneqq (y^{(k)}_{e_1}\ddd y^{(k)}_{e_n})$.
		If \eqref{opt:gpop-pmi} has a unique minimizer $x^*$, then $\lim_{k\to\infty} u^{(k)} = x^*$. 

	 \end{enumerate}
\end{theorem}
\begin{proof}
The first result is shown in~\cite[Theorem~10.4.1]{Nie2023Book}.

By~\cite[Theorem~4.2]{huang2025complexity}, there exist scalar polynomials $\hat{\omega}_1\ddd \hat{\omega}_{l} \in \Qm{[\Omega]}$ such that $\omega(x)\succeq 0$ for every $\omega\in \Omega$ if and only if every $\hat{\omega}_i(x) \ge 0$.
Since $\iq[\Phi, \Psi, \Omega]$ is Archimedean, there exists $B > 0$ such that $B-x^Tx \in \iq[\Phi, \Psi, \Omega]$.
Therefore, denote $\hat{\omega} = (\hat{\omega}_1\ddd \hat{\omega}_l)$, then (\ref{opt:gpop-pmi}) is equivalent to 
\be \label{opt:gpop-pmi_equiv}
\left\{ \begin{array}{lcl}
	\theta^* = & \Min_{x\in \re^n} & \theta(x)\\
	& \st & \phi(x) = 0~(\phi \in \Phi), \\
	&     & \psi(x) \ge 0~(\psi \in \Psi), \\
	&     & \hat{\omega}(x)\ge 0,\ B-x^Tx \ge 0.
\end{array}
\right.
\ee
Let $\hat{\Psi} = \Psi \cup \{ \hat{\omega}_i: i \in [l] \} \cup \{B - x^Tx\}$.
The $k$th order SOS relaxation to the above is
\be \label{opt:gpop-pmi-sosrelax_alter}
\left\{ \begin{array}{lcl}
	\hat{\theta}_k := & \Max & \gamma \\
	& \st & \theta - \gamma \in \iq[\Phi,\hat{\Psi}]_{2k}.
\end{array}
\right.
\ee
Since every $\hat{\omega}_i$ and $B-x^Tx$ belongs to $\iq[\Phi, \Psi, \Omega]$, there exists $k'$ such that for all $k$ big enough, it holds:
\[ \iq[\Phi,\hat{\Psi}]_{2k} \subseteq \iq[\Phi, \Psi, \Omega]_{2(k+k')}. \]
It is clear that $\iq[\Phi,\hat{\Psi}]$ is Archimedean.
We have $\lim_{k\to \infty} \hat{\theta}_k = \theta^*$ and the following holds for all $k$ big enough
\[  \hat{\theta}_k \le \theta^{sos}_{k+k'} \le \theta^{mom}_{k+k'}. \]
The above implies that the sequence $\{ y^{(k)}\}_{k=1}^{\infty}$ of minimizers of (\ref{opt:gpop-pmi-momrelax}) is {\it asymptotically optimal} (see~\cite{Nie2013FlatTruncation}) for the dual problem (\ref{opt:gpop-pmi-sosrelax_alter}), which is the $k$th order moment relaxation of (\ref{opt:gpop-pmi_equiv}).
Suppose $x^*$ is the unique global minimizer of (\ref{opt:gpop-pmi}).
It is also the unique global minimizer for (\ref{opt:gpop-pmi_equiv}). 
Thus, the second item follows from~\cite[Theorem~3.3]{Nie2013FlatTruncation}.
\end{proof}
For finding local GNEs, when $\Theta$ is a generic positive definite matrix, the MPOs (\ref{opt:min-noenum-HGNE-first}) and (\ref{opt:min-noenum-HGNE-more}) have a unique minimizer when they are feasible.
This can be shown in the same way as in~\cite[Theorem~4.2]{NieTang2023NEP}.
Therefore, Theorem~\ref{thm:gpop-pmi-convergence} shows the asymptotic convergence to the global minimizer of Algorithm~\ref{alg:solve-gpop-pmi} for solving MPOs (\ref{opt:min-noenum-HGNE-first}) and (\ref{opt:min-noenum-HGNE-more}).
We refer to~\cite{nie2013polynomial,Nie2014OptCdt,de2011lasserre} for results on the tightness of the Moment-SOS hierarchy, to~\cite{deKlerkLaurent2019Survey} for a survey of convergence rates for moment relaxations, and to~\cite{Nie2023Book,NieHuang2025FinteConvPMI} for recent results on the matrix Moment-SOS hierarchy.
We end this section by the following result which concerns the case that $\phi(x) = 0 \ (\phi\in \Phi)$ gives a finite real variety, and is shown in~\cite{nie2013polynomial}.
We remark that the finite real variety assumption holds for generic POPs (see~\cite{nie2009algebraic}) and generic GNEPs (see~\cite{NieTang2022DegreeGNE}).
\begin{theorem} 
	Suppose (\ref{opt:gpop-pmi}) is one of (\ref{opt:min-noenum-HGNE-first}), (\ref{opt:max-noenum-HGNE-check-delta}), or (\ref{opt:min-noenum-HGNE-more}).
	Assume it is feasible, and the real variety given by $\Phi$ is a finite set. 
	Then $\theta^{mom}_k = \theta^*$ and the flat truncation (\ref{cndt:ft}) holds for all $k$ that is big enough. 
\end{theorem}

\section{Numerical experiments}
\label{sect:numerical}

{
In this section, we used Algorithm~\ref{alg:HGNE-localgne} to find
$H$-GNEs and local GNEs for GNEPs with quasi-linear constraints
and for the nonlinear cases considered in Section~\ref{sc:GNEP_nonlinear}.
}
All experiments were implemented in MATLAB R2023B on an Apple Macbook Pro with Apple M3 Pro chips and RAM 18.0 GB, in macOS Sonoma 14.5 system. 
In addition, all optimization problems 
were solved by MATLAB software package 
{\tt YALMIP}~\cite{Lofberg2004YALMIP}, 
in which the SDP solver {\tt Mosek}~\cite{Mosek2019UserGuide} was called. 
We give the computational results with four decimal digits.
For each example, we let $\Theta\coloneqq R^T R/{(n+1)}$, where $R$ was randomly generated by $R=\mathtt{randn}(n+1)$ with the seed $\mathtt{rng}(1)$.

For the $i$th player's subproblem of the GNEP (\ref{eq:GNEP})
with quasi-linear constraints (\ref{eq:gij}), if $A_iA_i^T$
is nonsingular, then we have the polynomial LME
\be\label{eq:smallLME_GNEP}
\lmd_i=(A_iA_i^T)^{-1}A_i\nabla_{x_i}f_i(x).
\ee
For other types of constraints, the LMEs are given explicitly in the corresponding examples.
The local optimality of each computed $H$-GNE was checked by Algorithm~\ref{alg:check}.
To show the effectiveness of exploiting the second order optimality
conditions, we also tested finding GNEs under the framework of Algorithm~\ref{alg:HGNE-localgne} but only used the KKT condition.
That is, we replaced every $\mathscr H_i$ by $\mathscr G_i$.
In this case, the points produced in Step~2 are KKT points
and need not be $H$-GNEs.

\begin{example}\label{ex:localGNE}
Consider the GNEP in Example~\ref{ex:infi}.
We implemented Algorithm~\ref{alg:HGNE-localgne} with the rLME given by (\ref{eq:rLME_infi}).
It took around 1.0415 seconds to find two $H$-GNEs:
\[ (1.0000,0.0000,1.0000,1.0000),\quad (0.0000,1.0000,1.0000,1.0000).  \]
Both of them are local GNEs, as shown in Example~\ref{ex:infi}.
Algorithm~\ref{alg:HGNE-localgne} also certified that these are all the $H$-GNEs.
In contrast, if we only used the KKT conditions, we obtained three points in the following order:
\[
\begin{aligned}
 &(1.0000,0.0000,1.0000,1.0000),\\
 &(0.5714,0.4286,1.0000,1.0000),\\
 &(0.4870,0.0000,1.5000,1.0130).
\end{aligned}
\]
The first point is a spurious local GNE, while the latter two are not $H$-GNEs.
After that, the KKT-only approach could not proceed to find an appropriate $\delta > 0$ as in Step~4 of Algorithm~\ref{alg:HGNE-localgne}.
It failed to find the remaining local GNE. 
\end{example}

\begin{example}\label{ex:lgne_new6}
	Consider the GNEP
	\begin{equation*}
		\left\{
		\begin{array}{rl}
			\Min_{x_1\in\sR^3} & x_{1,1}^2 - x_{1,2}x_{1,3} + 1.5x_{1,1}x_{2,2} - x_{1,3}x_{2,1} \\
			\st & x_{1,1} + 2x_{1,2} - x_{2,1}^2 + 1 \ge 0, \\
			& 1 - x_{1,2} - x_{1,3} + x_{2,2} \ge 0,
		\end{array}
		\right.
	\end{equation*}
	\begin{equation*}
		\left\{
		\begin{array}{rl}
			\Min_{x_2\in\sR^3} & -x_{2,1}x_{2,2} + x_{2,3}^2 + x_{1,2}x_{2,1} - 0.5x_{1,3}x_{2,2}\\
			\st & 2x_{2,1} + x_{2,2} - x_{1,1}^2 + 1 \ge 0, \\
			& x_{2,2} + 2x_{2,3} - x_{1,3} + 1 \ge 0.
		\end{array}
		\right.
	\end{equation*}
We implemented Algorithm~\ref{alg:HGNE-localgne} with the LME given by (\ref{eq:smallLME_GNEP}).
It took around 0.8314 second to find one spurious local GNE:
\begin{gather*}
	(0.0000, 0.7500, 0.2500, -0.5000, 0.0000, 0.0000).
\end{gather*}
It also certified that this is the unique $H$-GNE.
In contrast, if we only used KKT conditions, then it took around 2.5826 seconds to find 6 KKT points.
The $H$-GNE mentioned above was included, while the other 5 KKT points are not $H$-GNEs.
\end{example}

\begin{example} \label{ex:lgne_haskkt_nolgne}
Consider the following variation of the GNEP in Example~\ref{ex:lgne_new6}:
	\begin{equation*}
		\left\{
		\begin{array}{rl}
			\Min_{x_1\in\sR^3} & x_{1,1}^2 - x_{1,2}x_{1,3} + 1.5x_{1,1}x_{2,2} - x_{1,3}x_{2,1} \\
			\st & x_{1,1} + 2x_{1,2} - x_{2,1}^2 + 1 \ge 0, \\
			& 1 - x_{1,2} - x_{1,3} + x_{2,2} \ge 0,
		\end{array}
		\right.
	\end{equation*}
	\begin{equation*}
		\left\{
		\begin{array}{rl}
			\Min_{x_2\in\sR^3} & -x_{2,1}x_{2,2} + x_{2,3}^2 + x_{1,2}x_{2,1} - 0.5x_{1,3}x_{2,2} \\
			\st & 1 + x_1^Tx_1 - x_{2,1} - x_{2,2} - x_{2,3} \ge 0, \\
			& x_{2,1}\ge 0,\ x_{2,2}\ge 0,\ x_{2,3}\ge 0.
		\end{array}
		\right.
	\end{equation*}
For the first player, the LME is given by (\ref{eq:smallLME_GNEP}).
For the second player, the LMEs are
\[ \lmd_{2,1} = -\frac{x_2^T\nabla_{x_2}f_2}{1 + x_1^Tx_1},
\quad
\lmd_{2,j+1} = \frac{\partial f_2}{\partial x_{2,j}} + \lmd_{2,1},\quad j = 1\ddd 3.
\]
Algorithm~\ref{alg:HGNE-localgne} took around 0.6545 second to detect the nonexistence of $H$-GNEs and local GNEs.
In contrast, if we only used KKT conditions, then it found that the zero vector is a KKT point for the GNEP, but it could not proceed to find other KKT points or certify their nonexistence, due to some numerical issue.
\end{example}

\begin{example}\label{ex:lgne_new2_txd}
	Consider the GNEP
	\begin{equation*}
		\left\{
		\begin{array}{rl}
			\Min_{x_1\in\sR^2} & 0.25\,x_{1,1}^4 - 0.5\,x_{1,1}^2 + 0.2\,x_{1,1}x_{2,1} + 0.5\,x_{1,2}^2 \\
			\st & 3-x_{1,1}-0.5\,x_{2,1}-x_{1,2}\ge 0, \\
			& 2+x_{1,1}-x_{2,2}\ge 0,
		\end{array}
		\right.
	\end{equation*}
	\begin{equation*}
		\left\{
		\begin{array}{rl}
			\Min_{x_2\in\sR^2} & 0.25\,x_{2,1}^4 - 0.5\,x_{2,1}^2 + 0.2\,x_{1,1}x_{2,1} + 0.5\,x_{2,2}^2 \\
			\st & 3-x_{2,1}-0.4\,x_{1,1}-x_{2,2}\ge 0, \\
			& 2+x_{2,1}-x_{1,2}\ge 0.
		\end{array}
		\right.
	\end{equation*}
We implemented Algorithm~\ref{alg:HGNE-localgne} with the LME given by (\ref{eq:smallLME_GNEP}).
It took around 1.2187 seconds to find the four local GNEs, 
two of which are global GNEs and the other two are spurious local GNEs, as listed in Table~\ref{table:lgne_new2_txd_results}.
\begin{table}[htb!]
    \centering
    \captionsetup{font=small}
    \caption{Numerical results for Example~\ref{ex:lgne_new2_txd}. Glob.\ and Spur.~loc.\ stand for global and spurious local, respectively. The SCC holds for every entry marked SOSC.}
    \label{table:lgne_new2_txd_results}
    \footnotesize
    \begin{tabular}{@{}cccc@{}}
        \toprule
        $u$ & P1 & P2 & GNE type \\
        \midrule
        $(\phantom{-}1.0954, 0.0000, -1.0954, 0.0000)$ & Glob. & Glob. & Glob. \\
        $(-1.0954, 0.0000, \phantom{-}1.0954, 0.0000)$ & Glob. & Glob. & Glob. \\
        $(\phantom{-}0.8944, 0.0000, \phantom{-}0.8944, 0.0000)$ & SOSC & SOSC & Spur.~loc. \\
        $(-0.8944, 0.0000, -0.8944, 0.0000)$ & SOSC & SOSC & Spur.~loc. \\
        \bottomrule
    \end{tabular}
\end{table}
\noindent Algorithm~\ref{alg:HGNE-localgne} also certified that these are the only $H$-GNEs.
In contrast, if we only used KKT conditions, then we obtained 9 KKT points, but five of them are not $H$-GNEs.
\end{example}

\begin{example} \label{ex:coupled_gnep_ball}
Consider the following non-convex GNEP with coupled spherical constraints:
	\begin{equation*}
		\left\{
		\begin{array}{rl}
			\Min_{x_1\in\sR^3} & x_{1,1}^2 - x_{1,2}x_{1,3} + 1.5x_{1,1}x_{2,2} - x_{1,3}x_{2,1} \\
			\st & 1 + 0.5x_2^Tx_2 - x_1^Tx_1 \ge 0,
		\end{array}
		\right.
	\end{equation*}
	\begin{equation*}
		\left\{
		\begin{array}{rl}
			\Min_{x_2\in\sR^3} & -x_{2,1}x_{2,2} + x_{2,3}^2 + x_{1,2}x_{2,1} - 0.5x_{1,3}x_{2,2} \\
			\st & 1 + 0.5x_1^Tx_1 - x_2^Tx_2 \ge 0.
		\end{array}
		\right.
	\end{equation*}
For each player $i = 1, 2$, the LME is given by
\[
	\lmd_i(x) = -\frac{x_i^T\nabla_{x_i}f_i(x)}{2(1 + 0.5x_{-i}^Tx_{-i})}.
\]
Algorithm~\ref{alg:HGNE-localgne} took around 2.8116 seconds to find four spurious local GNEs as listed in Table~\ref{table:coupled_gnep_ball_results}.
It also certified that these are the only $H$-GNEs.
In contrast, if we only used the KKT conditions, then it took 3.7517 seconds to find $9$ KKT points, and $5$ of them are not $H$-GNEs.
\begin{table}[htb!]
    \centering
    \captionsetup{font=small}
    \caption{Numerical results for Example~\ref{ex:coupled_gnep_ball}. Glob.\ denotes global optimality and Spur.~loc.\ denotes a spurious local GNE. The SCC holds for every entry marked SOSC.}
    \label{table:coupled_gnep_ball_results}
    \footnotesize
    \begin{tabular}{@{}cccc@{}}
        \toprule
        $u$ & P1 & P2 & GNE type \\
        \midrule
        $(-0.4596, -1.3050, -0.2931, \phantom{-}1.2391, \phantom{-}0.6816, 0.0000)$ & SOSC & SOSC & Spur.~loc. \\
        $(\phantom{-}0.4596, \phantom{-}1.3050, \phantom{-}0.2931, -1.2391, -0.6816, 0.0000)$ & SOSC & SOSC & Spur.~loc. \\
        $(\phantom{-}0.5793, -0.7764, -1.0303, -0.5908, -1.2849, 0.0000)$ & Glob. & SOSC & Spur.~loc. \\
        $(-0.5793, \phantom{-}0.7764, \phantom{-}1.0303, \phantom{-}0.5908, \phantom{-}1.2849, 0.0000)$ & Glob. & SOSC & Spur.~loc. \\
        \bottomrule
    \end{tabular}
\end{table}
\end{example}

\begin{example} \label{ex:coupled_gnep_annular}
Consider the following non-convex GNEP with coupled annular constraints:
	\begin{equation*}
		\left\{
		\begin{array}{rl}
			\Min_{x_1\in\sR^2} & 0.5(x_{1,1} - 0.2)^2 - 0.5x_{1,2}^2 + 2.5x_{1,2}x_{2,2} \\
			\st & \|x_1 - 0.5x_2\|_2^2 - 1 \ge 0, \\
			& 2 - \|x_1 - 0.5x_2\|_2^2 \ge 0,
		\end{array}
		\right.
	\end{equation*}
	\begin{equation*}
		\left\{
		\begin{array}{rl}
			\Min_{x_2\in\sR^2} & 0.5(x_{2,1} + 0.2)^2 - 0.5x_{2,2}^2 + 2.5x_{1,2}x_{2,2} \\
			\st & \|x_2 - 0.5x_1\|_2^2 - 1 \ge 0, \\
			& 2 - \|x_2 - 0.5x_1\|_2^2 \ge 0.
		\end{array}
		\right.
	\end{equation*}
For $i=1,2$, the LMEs are given by
\[
    \begin{aligned}
        \lmd_{i,1}(x) &= 0.5\bigl(2 - \|x_i - 0.5x_{-i}\|_2^2\bigr)(x_i - 0.5x_{-i})^T\nabla_{x_i} f_i(x), \\
        \lmd_{i,2}(x) &= -0.25\bigl(\|x_i - 0.5x_{-i}\|_2^2 - 1\bigr)(x_i - 0.5x_{-i})^T\nabla_{x_i} f_i(x).
    \end{aligned}
\]
For both players, there are two nonlinear inequality constraints, but they cannot be active simultaneously.
We consider the following three mutually exclusive cases for each player \(i\).
\begin{itemize}
    \item If neither constraint is active, then the SONC requires $W_i(x, \lambda_i(x)) \succeq 0$;
    \item If only $g_{i,1}$ is active, then the SONC becomes 
    \[Q_{i,1}(x)^T W_i(x, \lambda_i(x)) Q_{i,1}(x) \succeq 0;\]
    \item If only $g_{i,2}$ is active, then the SONC becomes \[Q_{i,2}(x)^T W_i(x, \lambda_i(x)) Q_{i,2}(x) \succeq 0.\]
\end{itemize}
In the above, $Q_{i,j}(x)$ ($j = 1, 2$) is the polynomial matrix constructed as in~\eqref{eq:Qi_size} for $g_{i,j}(x)$. Let
\begin{align*}
    \hat{H}_{i,0}(x) &:= g_{i,1}(x) g_{i,2}(x) W_i(x, \lambda_i(x)), \\
    \hat{H}_{i,1}(x) &:= g_{i,2}(x) Q_{i,1}(x)^T W_i(x, \lambda_i(x)) Q_{i,1}(x), \\
    \hat{H}_{i,2}(x) &:= g_{i,1}(x) Q_{i,2}(x)^T W_i(x, \lambda_i(x)) Q_{i,2}(x),
\end{align*}
We may then replace~\eqref{eq:Hi_nonlinear} by
\[
    \mathscr{H}_i := \bigl\{ x \in \mathscr{G}_i \;\big|\; \hat{H}_{i,0}(x) \succeq 0, \; \hat{H}_{i,1}(x) \succeq 0, \; \hat{H}_{i,2}(x) \succeq 0 \bigr\}.
\]
Analogously, we implemented the extended Algorithm~\ref{alg:HGNE-localgne}, and it took around 0.4820 second to find two global GNEs as shown in Table~\ref{table:coupled_gnep_annular_results}.
It also certified that these are the only $H$-GNEs.
In contrast, if we only used the KKT conditions, then it took 0.8065 second to find  $8$ KKT points, while $6$ of them are not $H$-GNEs.
\begin{table}[htb!]
    \centering
    \captionsetup{font=small}
    \caption{Numerical results for Example~\ref{ex:coupled_gnep_annular}. Glob.\ denotes global optimality in columns P1 and P2 and a global GNE in the last column.}
    \label{table:coupled_gnep_annular_results}
    \footnotesize
    \begin{tabular}{@{}cccc@{}}
        \toprule
        $u$ & P1 & P2 & GNE type \\
        \midrule
        $(0.0444, \phantom{-}0.9418, -0.0444, -0.9418)$ & Glob. & Glob. & Glob. \\
        $(0.0444, -0.9418, -0.0444, \phantom{-}0.9418)$ & Glob. & Glob. & Glob. \\
        \bottomrule
    \end{tabular}
\end{table}
\end{example}

\begin{example} \label{ex:coupled_gnep_nonellipsoid}
Consider the following non-convex GNEP:
	\begin{equation*}
		\left\{
		\begin{array}{rl}
			\Min_{x_1\in\sR^2} & 2\|x_1\|^2 + 3x_{1,1}x_{2,2} - 2x_{1,2}x_{2,1} - 4x_{1,1} + 2x_{1,2} \\
			\st & -1 + \tfrac12 x_1^T x_2 - \tfrac12 x_1^T A_1 x_1 \ge 0,
		\end{array}
		\right.
	\end{equation*}
	\begin{equation*}
		\left\{
		\begin{array}{rl}
			\Min_{x_2\in\sR^2} & 2\|x_2\|^2 + 2x_{1,2}x_{2,1} - x_{1,1}x_{2,2} + 4x_{2,1} - 2x_{2,2} \\
			\st & -1 + \tfrac12 x_1^T x_2 - \tfrac12 x_2^T A_2 x_2 \ge 0,
		\end{array}
		\right.
	\end{equation*}
where the matrices $A_1$, $A_2$ and the LMEs are
\[
	A_1 = \begin{bmatrix} 2 & 1 \\ 1 & -1 \end{bmatrix}, \quad
	A_2 = \begin{bmatrix} -1 & 1 \\ 1 & 2 \end{bmatrix},\quad 
	\lmd_i(x) = \frac{\nabla_{x_i} g_i(x)^T \nabla_{x_i} f_i(x)}{\|\nabla_{x_i} g_i(x)\|^2 + g_i(x)^2}.
\]
Algorithm~\ref{alg:HGNE-localgne} found four spurious local GNEs in Table~\ref{table:coupled_gnep_nonellipsoid_results} in 3.2253 seconds, and certified they are all the $H$-GNEs.
In contrast, if we only used the KKT condition, then it could find three of these four $H$-GNEs, but failed to find the last one due to some numerical issue (up to relaxation order equals four).
\begin{table}[htb!]
    \centering
    \captionsetup{font=small}
    \caption{Numerical results for Example~\ref{ex:coupled_gnep_nonellipsoid}. Glob.\ and Spur.~loc.\ stand for global and spurious local, respectively. The SCC holds for every entry marked SOSC.}
    \label{table:coupled_gnep_nonellipsoid_results}
    \footnotesize
    \begin{tabular}{@{}cccc@{}}
        \toprule
        $u$ & P1 & P2 & GNE type \\
        \midrule
        $(-0.3979, \phantom{-}0.8533, -1.4267, \phantom{-}0.4005)$ & SOSC & SOSC & Spur.~loc. \\
        $(\phantom{-}0.5714, -1.5968, -1.6145, \phantom{-}0.5003)$ & Glob. & SOSC & Spur.~loc. \\
        $(\phantom{-}0.9291, -0.9691, \phantom{-}0.8737, -0.1803)$ & Glob. & SOSC & Spur.~loc. \\
        $(\phantom{-}0.0818, \phantom{-}1.5328, \phantom{-}1.3338, -0.1269)$ & SOSC & SOSC & Spur.~loc. \\
        \bottomrule
    \end{tabular}
\end{table}
\end{example}

\begingroup

\begin{example}\label{ex:river-basin}
Consider a variation of the river basin pollution problem in~\cite{Facchinei2010GNE-Penalty}. 
Suppose that five firms produce the same good, and let $x_i$ be the output of firm~$i$.
Denote by $S\coloneqq \sum_{i=1}^5 x_i$ the total output. The market price is $p=0.65-0.2S$.
There are two monitoring stations.
One station limits the pollution from firms $1$--$3$ by imposing
\[ h^{(1)}(x) \coloneqq 1-a_{1,1}x_1-a_{1,2}x_2-a_{1,3}x_3\geq0,\]
while the other station limits the pollution from firms $3$--$5$ by imposing
\[h^{(2)}(x)\coloneqq 1-a_{2,3}x_3-a_{2,4}x_4-a_{2,5}x_5\geq0.\]
Each firm maximizes its profit subject to the pollution limits.
This yields the GNEP such that for $i\ne3$, Firm~$i$ solves
\begin{equation*}
 \left\{
 \begin{array}{rl}
  \Min_{x_i\in\sR} & \alpha_i x_i^4+\beta_i x_i^3+\gamma_i x_i^2+(\delta_i-p)x_i\\
  \st & h^{(j)}(x) \ge 0,\quad  x_i\geq0,
 \end{array}
 \right.
\end{equation*}
where $j = 1$ if $i \in  \{1,2\}$, and $j = 2$ if $i \in\{4,5\} $.
Also, the subproblem for firm~3 is
\begin{equation*}
 \left\{
 \begin{array}{rl}
  \Min_{x_3\in\sR} & f_3(x)=\alpha_3 x_3^4+\beta_3 x_3^3+\gamma_3 x_3^2+(\delta_3-p)x_3\\
  \st & h^{(1)}(x)\ge0 ,\quad  h^{(2)}(x)\ge0 ,\quad x_3\geq0.
 \end{array}
 \right.
\end{equation*}
For $i\ne3$, let $j=1$ for $i\in\{1,2\}$ and $j=2$ for $i\in\{4,5\}$,
then the LMEs are
\[
 \lmd_{i,1}(x)=
 -\frac{x_i\,\nabla_{x_i}f_i(x)}
 {h^{(j)}(x)+a_{j,i}x_i},\quad
 \lmd_{i,2}(x)=
 \frac{h^{(j)}(x)\,\nabla_{x_i}f_i(x)}
 {h^{(j)}(x)+a_{j,i}x_i}.
\]
For firm~3, let $q_3(x)=h^{(1)}(x)h^{(2)}(x)+x_3\bigl(a_{1,3}h^{(2)}(x)+a_{2,3}h^{(1)}(x)\bigr)$, then the LMEs are
\[
\begin{gathered}
 \lmd_{3,1}(x)=-\frac{1}{q_3(x)}x_3 h^{(2)}(x)\,\nabla_{x_3}f_3(x),\quad
 \lmd_{3,2}(x)=-\frac{1}{q_3(x)}x_3 h^{(1)}(x)\,\nabla_{x_3}f_3(x),\\
 \lmd_{3,3}(x)=\frac{1}{q_3(x)}h^{(1)}(x)h^{(2)}(x)\,\nabla_{x_3}f_3(x).
\end{gathered}
\]
We set the parameters for the GNEP as in the following table:
\[
 \begin{array}{c|@{\qquad}rrrrr}\hline
  i & 1 & 2 & 3 & 4 & 5\\ \hline
  \alpha_i & 0.5 & 0.3 & 3.5 & 2.5 & 3.25\\
  \beta_i  & -1 & -1 & -2 & -4 & -5\\
  \gamma_i & 0.375 & 1 & 0.2 & 2 & 2.5\\
  \delta_i & 0.4 & 0.12 & 0.15 & 0.20 & 0.22\\ 
  a_{1,i} & 0.6 & 0.4 & 0.75 & 0 & 0\\
  a_{2,i} & 0 & 0 & 0.6 & 1.4 & 1.68\\ \hline
 \end{array}
\]
Algorithm~\ref{alg:HGNE-localgne} found the local GNEs in 0.59 second, and certified that they are all the $H$-GNEs.
One of them is a spurious local GNE and the other one is global, which are exhibited in Table~\ref{table:river-basin-results}.
\begin{table}[htb!]
    \centering
    \captionsetup{font=small}
    \caption{Numerical results for Example~\ref{ex:river-basin}. Glob.\ and Spur.~loc.\ stand for global and spurious local, respectively. The SCC holds for all players marked SOSC.}
    \label{table:river-basin-results}
    \footnotesize
    \setlength{\tabcolsep}{3pt}
    \begin{tabular}{@{}cccc@{}}
        \toprule
        $u$ & P1 & P2 -- P5 & GNE type \\
        \midrule
        $(0.1042,\,0.2173,\,0.4467,\,0.0818,\,0.0566)$ & SOSC & SOSC & Spur.~loc. \\
        $(0.9854,\,0.1161,\,0.4042,\,0.0362,\,0.0241)$ & Glob. & Glob. & Glob. \\
        \bottomrule
    \end{tabular}
\end{table}
In contrast, if we only used the KKT condition, then it took 1.0288 seconds to find three KKT points, one of which is not an $H$-GNE.
\end{example}
\endgroup

\begingroup

\begin{example}\label{ex:electricity-quadratic}
Consider the electricity market model in~\cite{Contreras2004ElectricityMarkets}. Three firms operate $n_1=1$, $n_2=2$
and $n_3=3$ generators, respectively. 
Let $x_{i,j}$ be the output of generator $j$ of firm $i$.
All firms share a limit on the total production, that 
$$S\coloneqq\sum_{i=1}^3\sum_{j=1}^{n_i}x_{i,j} \le 2.$$
Suppose the market electricity price is
$p(S)=1+\tfrac12(2-S)^2$ per unit, and the unit cost for $i$th firm's $j$th generator is 
\[\tfrac12 c_{i,j}x_{i,j}^2+d_{i,j}x_{i,j}.\]
Each firm aims to maximize its profit.
This yields the following GNEP:
\[\left\{
 \begin{array}{cl}
 \Min\limits_{x_i\in\sR^{n_i}} &
 \displaystyle\sum_{j=1}^{n_i}
 \left(\tfrac12 c_{i,j}x_{i,j}^2+(d_{i,j}-p(S))x_{i,j}\right)\\[2pt]
 \st & 2-S\geq 0,\quad x_i\geq 0 .
 \end{array}\right.
\]
We set the parameters for the GNEP as in the following table:
\[
 \begin{array}{c|@{\qquad}cccccc}\hline
  (i,j) & (1,1) & (2,1) & (2,2) & (3,1) & (3,2) & (3,3)\\ \hline
  c_{i,j} & 0.1 & 2 & 2 & 2 & 2 & 2\\
  d_{i,j} & 0.39 & 1.05 & 1.05 & 1.05 & 1.05 & 1.05\\ \hline
 \end{array}
\]
Let $q_i=2-\sum_{\ell\ne i}\sum_{j=1}^{n_\ell}x_{\ell,j}$. For each $i=1\ddd 3$, the LMEs are
\[
 \lmd_{i,1}=-\frac{x_i^\T\nabla_{x_i}f_i(x)}{q_i},\qquad
 \lmd_{i,j+1}=\frac{\partial f_i}{\partial x_{i,j}}+\lmd_{i,1},
 \quad j=1,\ldots,n_i.
\]
Algorithm~\ref{alg:HGNE-localgne} took around 14.97 seconds to find two spurious local GNEs, as shown in Table~\ref{table:electricity-quadratic-results}.
\begin{table}[htb!]
    \centering
    \captionsetup{font=small}
    \caption{Numerical results for Example~\ref{ex:electricity-quadratic}. Glob.\ denotes global optimality and Spur.~loc.\ denotes a spurious local GNE. The SCC holds for every entry marked SOSC.}
    \label{table:electricity-quadratic-results}
    \footnotesize
    \setlength{\tabcolsep}{3pt}
    \begin{tabular}{@{}cccc@{}}
        \toprule
        $u$ & P1 & P2 -- P3 & GNE type \\
        \midrule
        $(1.0788,\,0.0538,\,0.0538,\,0.0448,\,0.0448,\,0.0448)$ & SOSC & Glob. & Spur.~loc. \\
        $(2.0000,0.0000,0.0000,0.0000,0.0000,0.0000)$ & SOSC & Glob. & Spur.~loc. \\
        \bottomrule
    \end{tabular}
\end{table}
It also certified that these are the only $H$-GNEs.
Interestingly, we remark that at the second local GNE, both $q_2$ and $q_3$ equal zero, but the algorithm could still find all local GNEs.
In contrast, if we only used the KKT condition, then it found three KKT points, one of which is not an $H$-GNE, but the completeness of the computed KKT set could not be certified due to the numerical issue.
\end{example}
\endgroup

\section{Conclusions}
\label{sect:conclusions}

We study how to exploit the second-order optimality
conditions to find local GNEs for GNEPs given by polynomials.
For GNEPs with quasi-linear constraints, we give a basic semialgebraic
representation of the set of $H$-GNEs. Based on this representation,
we formulate MPOs for finding $H$-GNEs and solve them using the
matrix Moment-SOS hierarchy. 
Then, we check whether the computed $H$-GNEs are local GNEs by applying the SOSC and solving polynomial
optimization problems. 
Furthermore, we extend our approach to GNEPs
in which some or all players have a single nonlinear constraint
and the remaining players have quasi-linear constraints.
Under mild assumptions, our method can find all $H$-GNEs when there are finitely many of them, even if there are
infinitely many KKT points. 
Moreover, we show that for GNEPs given by generic polynomials satisfying the degree assumptions
in Theorem~\ref{thm:zariski_open}, the set of $H$-GNEs equals the set of local GNEs. 
Numerical experiments demonstrate the effectiveness of our method.

\subsection*{Declaration on the Use of AI} 
During the preparation of this work, we used ChatGPT and Gemini to assist with language editing and numerical experiments.
We bear full responsibility for the clarity and explainability of the results, as well
as the accuracy, integrity, and originality of the submitted work.

\subsection*{Acknowledgements}
The authors would like to thank Jiawang Nie and Suhan Zhong for fruitful discussions.
Xindong Tang was partially supported by the Hong Kong Research Grants Council HKBU-15303423, HKBU-22304125, and NSFC Young Scientists Fund, grant number 12301407.
 
\appendices

\section{Verifying local optimality for $H$-GNEs}
\label{sc:verify}
For the GNEP (\ref{eq:GNEP}), let $u$ be an $H$-GNE.
We study how to check whether $u$ is a local GNE.
We may check whether it is a local GNE by checking if $u_i$ is a local minimizer of $\mbox{F}_i(u_{-i})$ for every $i = 1\ddd N$.
This can be done by applying the SOSC or solving each player's subproblem.
We summarize these procedures in the {following} algorithm.
\begin{algorithm} \label{alg:check}
	For the GNEP (\ref{eq:GNEP}), let $u$ be an $H$-GNE.
	Initiate $u_{global} = u_{local} = {\tt true}$ and $i = 1$.
	Select parameters $\xi_0 > 0$, $\rho \in (0,1)$, and a small $\xi_1 \in (0, \xi_0)$ (e.g., $\xi_0 = 1$, $\rho = 0.5$, and $\xi_1 = 10^{-6}$).
	\begin{enumerate}
		\item [\it Step 0]
		If $u_{local} = {\tt false}$, then output $u$ cannot be verified as a local GNE and stop.
		Otherwise, if $i > N$, then output $u$ is a global GNE when $u_{global} = {\tt true}$, 
        and output $u$ is a {spurious} local GNE if $u_{global} = {\tt false}$; then stop.
		
		\item[\it Step 1]
		If $u_{global} = {\tt false}$, go to Step~2.
		Otherwise, solve the POP
		\be\label{eq:HGNE_check_global} \left\{ \begin{array}{ccl}
			  \epsilon_{1}\coloneqq & \Min_{x_i} & f_i(x_i, u_{-i}) -f_i(u_i, u_{-i}) \\
			  & \st & g_{i,j}(x_i,u_{-i})=0 ~(j \in \idxEi),\quad g_{i,j}(x_i,u_{-i})\geq 0 ~(j \in \idxIi).
			   \end{array}
			\right.
		\ee
		If $\epsilon_1 \ge 0$, then update $i \coloneq i + 1$ and go back to Step~0;
		otherwise, switch $u_{global} \coloneq {\tt false}$ and go to the next step.

		\item[\it Step 2]
		Compute the active set $\mc{A}_i(u)$ and the matrix $B_i(u)$ whose columns {form} a basis for the tangent space $T_i(u)$.
		If 
		\[\lmd_{i,\mc{A}_i(u)\cap \mc{I}_i} > 0,\quad B_i(u)^TW_i(u,\lambda_i(u))B_i(u) \succ 0, \]
		then update $i \coloneq i + 1$ and go back to Step~0.
		Otherwise, let $\xi = \xi_0$ and go to the next step.
		
		\item[\it Step 3]
		If $\xi < \xi_1$, switch $u_{local} \coloneq {\tt false}$ and go back to Step~0.
		Otherwise, solve the POP 
			\be\label{eq:HGNE_check_local} \left\{ \begin{array}{ccl}
			  \epsilon_2\coloneqq & \Min_{x_i} & f_i(x_i, u_{-i}) -f_i(u_i, u_{-i}) \\
			  & \st & 
			   x_i \in X_i(u_{-i}),\quad 
			   \normtwo{x_i-u_i}^2 \leq \xi.
			   \end{array}
			\right.
			\ee
		\item[\it Step 4] If $\epsilon_2 \ge 0$, update $i\coloneq i + 1$ and go back to Step~0; otherwise, update $\xi \coloneq \rho\cdot \xi$ and go back to Step 3.
	\end{enumerate}
\end{algorithm}
We note that the POPs (\ref{eq:HGNE_check_global}) and (\ref{eq:HGNE_check_local}) in this algorithm can be solved by the Moment-SOS hierarchy.
Due to numerical errors, the computed values of $\epsilon_1$ and
$\epsilon_2$ may be slightly negative even when their exact values are zero.
In numerical computations, we regard $\epsilon_j$ as nonnegative
if $\epsilon_j\ge-10^{-6}$, for $j=1,2$.

\section{Zariski openness of optimality conditions}
\subsection{Basics about affine varieties and dimension}
We first review some basics about varieties and dimension.
We consider the affine space $\mathbb C^n$ equipped with the \emph{Zariski topology}, in which a subset is \emph{closed} if it is the common zero set of a collection of polynomials, and a subset is said to be \emph{open} if it is the complement of some closed subset.
Zariski closed sets in $\mathbb C ^n$ are also called \emph{affine varieties}.
Also, a subset is \emph{locally closed} if it is the intersection of an open set and a closed set. 
The \emph{closure} of $Z\subseteq \cpx^n$, denoted by $\operatorname{cl}(Z)$, is the smallest Zariski closed set containing $Z$.
An affine variety is said to be \emph{irreducible} if it cannot be written as the union of two proper closed subsets. 
Every affine variety can be decomposed as a finite union of maximal irreducible subvarieties, which are called its irreducible components.

Let $Y$ be an irreducible variety.
The \emph{dimension} of $Y$, denoted by $\dim Y$, is the largest integer $r$ such that there exist irreducible closed subsets $Y_0,Y_1\ddd Y_r$ satisfying
\[
Y_0\subsetneq Y_1\subsetneq\cdots\subsetneq Y_r\subseteq Y.
\]
If $Y$ is not irreducible, then $\dim Y$ equals the biggest dimension among all its irreducible components.
Moreover, for any subset $Z$, its dimension is defined as the dimension of its closure, i.e., $\dim Z \coloneqq \dim \operatorname{cl}(Z)$.
Finally, the \emph{codimension} of $Z$, as a subset of $\cpx^n$, is
\[\cod Z \coloneqq n-\dim Z.\]
Particularly, we have $\dim \cpx^n =n$, and 
\[\dim (X\times Y) = \dim X + \dim Y.\]
Let $X\subseteq\cpx^n$ and $Y\subseteq\cpx^m$ be locally closed sets.
A map $F:X\to Y$ is called a \emph{polynomial map} if each of its
components is a polynomial defined on $X$.
If there exists a bijective polynomial map $F:X\to Y$ whose inverse is also a polynomial map, then $X$ and $Y$ are \emph{isomorphic},
denoted by $X\cong Y$.
When $X$ and $Y$ are isomorphic, it holds $\dim X=\dim Y$.
If $Y$ is an irreducible affine variety and $X$ is a
nonempty closed subset of $Y$, then
\[
X\subsetneq Y \quad\Longleftrightarrow\quad \dim X<\dim Y;
\]
see~\cite[Theorem~1.19]{shafarevich2013basic}.
We refer to~\cite{shafarevich2013basic,harris1992algebraic} for more details about varieties and dimension.

\subsection{Some useful results}
Let $X$ and $Y$ be locally closed subsets, and let $F:X\to Y$ be a polynomial map.
The fibre of $F$ over $y\in Y$ is 
\[F^{-1}(y) = \{ x\in X: F(x) = y \}.\]
A useful result for dimension counting is the theorem on the dimension of fibres; see~\cite[Theorem~1.25]{shafarevich2013basic} and~\cite[Theorem~11.12]{harris1992algebraic}.
In the following, we present a convenient form of the theorem for our case.
\begin{lemma}\label{lm:fibre_dimension}
Let $X\subseteq\cpx^n$ be a nonempty locally closed set
and let $F:X\to\cpx^m$ be a polynomial map.
Then
\[
\dim F(X)\leq \dim X
\leq \dim F(X)+\max_{y\in F(X)}\dim F^{-1}(y).
\]
\end{lemma}

For $x=(x_1,\ldots,x_N)$ and fixed multi-degree $\bfd=(d_1,\ldots,d_N)\in\N^N$, let
\[
\cpx[x]_{\bfd}\coloneqq
\{q\in\cpx[x]:\deg_{x_k}q\le d_k,\ k\in[N]\}.
\]
For $u\in\cpx^n$, define the linear map $T_u$ by $(T_u(q))(x)=q(x+u)$.
It is clear that $T_u$ is a linear isomorphism of $\cpx[x]_{\bfd}$ with inverse $T_{-u}$.
The coefficients of $T_u(q)$ are polynomial functions of $u$ and the coefficients of $q$.
For a tuple of polynomials $p=(p_1,\ldots,p_r)$, we let
$T_u(p)=(T_u(p_1),\ldots,T_u(p_r))$.\par

\begin{lemma}\label{lm:shift}
For given multi-degrees $\bfd^1\ddd \bfd^r$,
let $\mathscr C=\prod_{j=1}^r\cpx[x]_{\bfd^j}$ be the coefficient space of $p=(p_1,\ldots,p_r)$.
Let \(W\subseteq\mathscr C\times\mathbb C^n\) be a locally closed subset such that for all $u\in\cpx^n$, it holds
\be\label{eq:shift_invariant}
(p,u)\in W
\quad\Longleftrightarrow\quad
(T_u(p),0)\in W.
\ee
Denote
\[
W_0:=\{p\in\mathscr C:(p,0)\in W\}.
\]
Then $W$ is isomorphic to $ W_0\times\mathbb C^n$ and
\[
\dim W=\dim W_0+n.
\]
\end{lemma}
\begin{proof}
Let $W$ be a locally closed subset such that (\ref{eq:shift_invariant}) holds, and let $\mc{T}$, $\hat{\mc{T}}$ be polynomial maps on $\mathscr C\times\mathbb C^n$ such that
\[\mc{T}(p,u) = (T_u(p),u),\quad 
\hat{\mc{T}}(p,u) = (T_{-u}(p),u). \]
Then $\mc{T}$ is an isomorphism from $\mathscr C\times\mathbb C^n$ to itself, whose inverse is $\hat{\mc{T}}$.
For any $(p,u) \in W$, by (\ref{eq:shift_invariant}),
it holds
\[T_u(p) \in W_0,\quad {\mc{T}}(p,u) = (T_u(p),u)\in W_0\times\mathbb C^n.\]
Conversely, for any $(p,u) \in W_0 \times \cpx^n$, we have
\[\hat{\mc{T}}(p,u) = (T_{-u}(p),u),\quad (T_{-u}(p))(u) = p(0).\]
So $\hat{\mc{T}}(p,u) \in W$.
This shows that $W$ and $W_0\times\mathbb C^n$ are isomorphic, and their dimensions are equal.
\end{proof}

The following lemma shows that taking inverse images under a surjective linear map preserves codimension.
\begin{lemma}\label{lm:surj_dim}
Let $V_1$ and $V_2$ be two complex affine spaces and let $T$ be a surjective linear map from $V_1$ to $V_2$.
Also, let $Z\subseteq V_2$ be a locally closed subset.
Then $T^{-1} (Z)$ is a locally closed subset of $V_1$ and
\[\cod Z = \cod T^{-1} (Z).\]
\end{lemma}
\begin{proof}
Since $T$ is surjective onto $V_2$, there exists a subspace $U\subset V_1$ such that
\[V_1 = U + \ker(T),\quad U\cong V_2.\]
Moreover, $T$ induces a linear isomorphism $\hat{T}$ between $U$ and $V_2$.
Thus, we have $x\in T^{-1} (Z)$ if and only if there exists $z\in Z$ and $v\in \ker(T)$ such that 
$$x = \hat{T}^{-1}(z)+ v.$$
This implies 
\[Z \times \ker(T) \cong T^{-1} (Z).\]
Therefore, since $\dim Z + \dim (\ker(T)) = \dim T^{-1} (Z)$ and $\dim(V_1)-\dim(V_2) =  \dim (\ker(T))$, we have
\[\cod T^{-1} (Z) = \dim(V_1) - \dim T^{-1} (Z) = \dim(V_2)- \dim Z  = \cod Z.\]
\end{proof}
The failure of SOSC can be characterized by rank deficient conditions. 
Let $u$ be an $H$-GNE with active sets $\mc{A}_1\ddd \mc{A}_N$.
For each $i$, let $l_i \coloneqq |\mc{A}_i|$, and 
define
\[
\widehat{M}_i(x,v) = 
\left[
\begin{array}{cccccccc}
\nabla_{x_i}f_i(x)&
J_{i,\mc{A}_i}(x)^T&
0
\\
\nabla^2_{x_i}f_i(x)v&
\nabla^2_{x_i}g_{i,\mc{A}_i}(x)v&
J_{i,\mc{A}_i}(x)^T
\end{array}
\right].
\]
Here $\nabla^2_{x_i}g_{i,\mc A_i}(x)v$ denotes the matrix with columns $\nabla^2_{x_i}g_{i,j}(x)v$ for $j\in\mc A_i$.
\begin{lemma}\label{lm:failure_SOSC}
Let $u$ be an $H$-GNE.
If the SOSC of the $i$th player's subproblem does not hold for $u$, then there exists $v\in \re^{n_i}$ such that 
\[\rank\, \widehat{M}_i(u,v) \le 2l_i,\quad J_{i,\mathcal A_i}(u)v=0 \quad v^Tv = 1.\]
\end{lemma}
\begin{proof}
If the SOSC fails at $u$, then there exist $i\in [N]$ and a nonzero $v \in \re^{n_i}$ such that
\be\label{eq:sosc_singular}
v^T\nabla_{x_i}^2L_i(u,\lmd_i)v=0,\qquad
J_{i,\mc{A}_i}(u)v=0.
\ee
Particularly, we may scale $v$ in the above such that $v^Tv = 1$.
Since $u$ is an $H$-GNE, the quadratic form given by $\nabla_{x_i}^2L_i(u,\lmd_i)$ is psd on the kernel of $J_{i,\mc{A}_i}(u)$. Hence, for every $w\in\ker J_{i,\mc{A}_i}(u)$ and every $t\in\re$,
\[
\begin{aligned}
0&\leq (v+tw)^T\nabla_{x_i}^2L_i(u,\lmd_i)(v+tw)\\
&=t^2w^T\nabla_{x_i}^2L_i(u,\lmd_i)w
+2t\,w^T\nabla_{x_i}^2L_i(u,\lmd_i)v,
\end{aligned}
\]
where the equality in the above follows from (\ref{eq:sosc_singular}). Since the inequality holds for both positive and negative $t$, it follows that
\[
w^T\nabla_{x_i}^2L_i(u,\lmd_i)v=0
\quad\text{for every }w\in\ker J_{i,\mc{A}_i}(u).
\]
Therefore, (\ref{eq:sosc_singular}) is equivalent to
\[\begin{gathered}
\nabla_{x_i}^2L_i(u,\lmd_i)v
\in {\rm Range}\big(J_{i,\mc{A}_i}(u)^T\big),\quad
J_{i,\mc{A}_i}(u)v=0.
\end{gathered}
\]
Thus, there exists $\lmd_{i,\mc A_i}=(\lmd_{i,j})_{j\in\mc A_i}$ and $\mu\in\re^{l_i}$ such that 
\[ \widehat{M}_i(u,v) [1\ -\lmd_{i,\mc A_i}^T\ -\mu^T]^T = 0. \]
This implies that 
\[\rank\, \widehat{M}_i(u,v) \le 2l_i. \]
\end{proof}

\subsection{Proof of Theorem~\ref{thm:zariski_open}}
For fixed multi-degrees in \eqref{deg:dij}, let $\mathscr C$ and $\mathscr C_{\re}$ be the space of complex and real coefficients of defining polynomials for the GNEP, i.e.,
\[\mathscr C =\prod_{i=1}^N\prod_{j=0}^{m_i}\cpx[x]_{\bm{d}_{i,j}},\quad 
\mathscr C_{\re} =\prod_{i=1}^N\prod_{j=0}^{m_i}\re[x]_{\bm{d}_{i,j}}.\]
We remark that for Theorem~\ref{thm:zariski_open}, it suffices to find proper Zariski closed subsets of $\mathscr C$ that contain the coefficient tuples for which the LICQ, SCC, and SOSC, respectively, fail at the points specified in the theorem.
This is because if a set $\mathscr{L}$ is a proper Zariski closed subset of $\mathscr C$, then $\mathscr{L}_{\re}\coloneqq \mathscr{L}\cap \mathscr C_{\re}$ must also be a proper Zariski closed subset of $\mathscr C_{\re}$.
Moreover, we remark that a result analogous to item~(i) of Theorem~\ref{thm:zariski_open} was given in~\cite[Theorem~3.1(ii)]{NieTang2022DegreeGNE}, but we still include the proof of item~(i) here for the completeness.

In the following, whenever the ambient space is clear from the context, 
we denote by $\pi_z$ the projection onto the block of coordinate of variables $z$.
We identify each fibre of $\pi_z$ with the corresponding subset of the space of the remaining variables.

\begin{proof}
It suffices to prove the theorem for a fixed tuple of active sets
\[\mc A=(\mc A_1\ddd\mc A_N)\in\mathscr P_1\times\cdots\times\mathscr P_N.\]
This is because there are only finitely many such tuples, and a finite union
of proper Zariski closed subsets of $\mathscr C$ is still
a proper Zariski closed subset, since $\mathscr C$ is irreducible.
Moreover, we let $l_i=|\mc A_i|$ for each $i$ and enumerate the constraints so that $\mc A_i=[l_i]$.
Let $J_i(x)\coloneqq J_{i,\mc{A}_i}(x)$ and
\[
M_i(x)\coloneqq
\big[\,\nabla_{x_i}f_i(x)\quad J_i(x)^T\,\big]
\in\cpx^{n_i\times(l_i+1)}.
\]
By the Fritz--John (FJ) condition for the GNEP (see~\cite{NieTang2022DegreeGNE}), every GNE  $x$ with active sets $\mc A$ satisfies
\[\rank\, M_i(x) \le l_i,\quad \forall i \in [N].\]

(i) Let $M^{\circ}_i(x) = J_i(x)^T\in\cpx^{n_i\times l_i}$ and let $W^1 = \cup_i W^{1,i} \subset  \mathscr C\times \cpx^n$ be the affine variety such that 
\[
W^{1,i}= \left\{(p,x)\in \mathscr C\times \cpx^n
\left|
\begin{array}{c} 
\rank\, M^{\circ}_i(x)\le l_i-1,\\
\rank\, M_j(x)\le l_j,\ \forall j\ne i,\\  
g_{1,\mc{A}_1}(x) = \cdots = g_{N,\mc{A}_N}(x)=0
\end{array}\right.\right\}.
\]
It is clear that $W^{1,i}$ satisfies (\ref{eq:shift_invariant}) for all $u\in\cpx^n$.
Then by Lemma~\ref{lm:shift}, we have
\be\label{eq:dimWi} \dim\, W^{1,i} = \dim W^{1,i}_0 + n,\ee
where $W^{1,i}_0$ is the fibre of the projection for $W^{1,i}$ such that
\[W^{1,i}_0 = 
\left\{p\in \mathscr C
\left|
\begin{array}{c} \rank\, M^{\circ}_i(0)\le l_i-1,\\
\rank\, M_j(0)\le l_j,\ \forall j\ne i,\\  
g_{1,\mc{A}_1}(0) = \cdots = g_{N,\mc{A}_N}(0)=0
\end{array}\right.\right\}.
\]
For each $k\in\mc A_i$, let $a_{i,k}\coloneqq\nabla_{x_i}g_{i,k}(0)$
be the vector of coefficients of the monomials $x_{i,1},\ldots,x_{i,n_i}$
in $g_{i,k}$. Then
\[
M_i^\circ(0)=J_i(0)^T
=\big[\,a_{i,1}\quad\cdots\quad a_{i,l_i}\,\big].
\]
Thus the first rank condition involves only the entries of these vectors.
Similarly, one may check that matrix in the second rank condition is given by the coefficients of the linear
terms in $x_j$ of $f_j$ and $g_j$ for $j\ne i$, and the third condition
involves only the constant terms of constraints.
These coefficients define subvarieties of $\mathscr C$ independently.
For each $j \ne i$, if $l_j \ge n_j$, then $\rank\, M_j(0)\le l_j$ holds trivially;
if $l_j < n_j$, it follows from~\cite[Proposition~12.2]{harris1992algebraic} that 
\be\label{eq:cod_Mj0} \cod\{p\in \mathscr C: \rank\, M_j(0)\le l_j\} = n_j-l_j.\ee
Similarly, if $1\le l_i\le n_i$, then
\[\cod\{p\in \mathscr C: \rank\, M^{\circ}_i(0)\le l_i-1\} = n_i-l_i+1.\]
If $l_i=0$, then $W^{1,i}$ is empty. If $l_i>n_i$, the first rank condition holds immediately and $n_i-l_i+1\le0$.
This yields
\[\cod W^{1,i}_0 \ge n_i-l_i+1 + \sum_{j\ne i}(n_j-l_j) + \sum_{k=1}^N l_k = n+1.\]
By (\ref{eq:dimWi}), we further have
\[\dim W^{1,i} = \dim W^{1,i}_0 + n = \dim \mathscr C - \cod W^{1,i}_0+n \le \dim \mathscr C-1.\]
Let $W^1\coloneqq W^{1,1}\cup W^{1,2}\cup \cdots\cup  W^{1,N}$,
and let $\pi_p$ denote the projection onto the coefficient tuple $p$.
Then $\pi_p(W^1)$ contains all coefficient tuples for which the LICQ fails at an FJ point with active sets $\mc A$.
Let $\mathscr{L}^1$ be the Zariski closure of $\pi_{p}(W^1)$. Then it follows from Lemma~\ref{lm:fibre_dimension} that
\be\label{eq:dim1} \dim \mathscr{L}^1 \le \dim W^1\le \dim \mathscr C-1 .\ee
This shows that $\mathscr{L}^1$ is a proper Zariski closed set of $\mathscr C$.

(ii) Now we consider the SCC.
For the GNEP given by $p$, 
suppose that the SCC of the $i$th player does not hold at a KKT point $u$.
Then there exists $k\in \mc{A}_i$ such that $(p,u) \in W^{2,i,k}$, where
\[
W^{2,i,k}= \left\{(p,x)\in \mathscr C\times \cpx^n
\left|
\begin{array}{c} 
\rank\, M'_{i,k}(x)\le l_i-1,\\
\rank\, M_j(x)\le l_j,\ \forall j\ne i,\\  
g_{1,\mc{A}_1}(x) = \cdots = g_{N,\mc{A}_N}(x)=0
\end{array}\right.\right\}.
\]
\[M'_{i,k}(x) \coloneqq \big[\,\nabla_{x_i}f_i(x)\quad J'_{i,k}(x)^T\,\big]
\in\cpx^{n_i\times l_i},\quad 
J'_{i,k}(x)\coloneqq J_{i,\mc{A}_i\setminus\{k\}}(x). \]
Then an argument for the dimension counting similar to part~(i) also shows that
\[ \dim W^{2,i,k} \le \dim \mathscr C-1.  \]
Thus if we let $W^2\coloneqq \bigcup_{i=1}^N\bigcup_{k\in\mc A_i\cap\mc I_i}W^{2,i,k}$, and let
 $\mathscr{L}^2$ be the Zariski closure of $\pi_{p}(W^2)$, then it follows from Lemma~\ref{lm:fibre_dimension} that
\[ \dim \mathscr{L}^2 \le \dim \mathscr C-1 .\]
This shows that $\mathscr{L}^2$ is also a proper Zariski closed set of $\mathscr C$.

(iii) 
For fixed $i$, we consider
\[
W^{3,i}\coloneqq \left\{(p,v,x)\in (\mathscr C\setminus\mathscr{L}^1)\times \cpx^{n_i} \times \cpx^n
\left|
\begin{array}{c} 
\rank\, \widehat{M}_i(x,v)\le 2l_i,\ v^Tv = 1,\\
J_{i,\mathcal A_i}(x)v=0,\\
\rank\, M_j(x)\le l_j,\ \forall j\ne i,\\  
g_{1,\mc{A}_1}(x) = \cdots = g_{N,\mc{A}_N}(x)=0
\end{array}\right.\right\}.
\]
By Lemma~\ref{lm:failure_SOSC}, for the GNEP given by $p$, if an $H$-GNE $u$ with active sets $\mc A$ fails to satisfy the SOSC, then either $p\in\mathscr L^1$ or there exists $v$ such that $(p,v,u)\in W^{3,i}$ for some $i$.
It is clear that (\ref{eq:shift_invariant}) holds for $W^{3,i}$, thus
\[\dim W^{3,i}  = \dim W^{3,i}_{0} + n,\]
where $W^{3,i}_0$ is the fibre of the projection onto $x$ over the origin, given by
\[
W^{3,i}_{0}\coloneqq \left\{(p,v)\in (\mathscr C\setminus\mathscr{L}^1)\times \cpx^{n_i}
\left|
\begin{array}{c} 
\rank\, \widehat{M}_i(0,v)\le 2l_i,\quad v^Tv = 1,\\
J_{i,\mathcal A_i}(0)v=0,\\
\rank\, M_j(0)\le l_j,\ \forall j\ne i,\\  
g_{1,\mc{A}_1}(0) = \cdots = g_{N,\mc{A}_N}(0)=0
\end{array}\right.\right\}.
\]
Let $\pi_v$ be the projection from $W^{3,i}_{0}$ to $v$.
For any fixed $\hat{v}$ with $\hat{v}^T\hat{v} = 1$, the fibre of the projection is
\be\label{eq:base_fibre}\pi^{-1}_v(\hat{v}) =  \left\{p\in \mathscr C\setminus\mathscr{L}^1
\left|
\begin{array}{c} 
\rank\, \widehat{M}_i(0,\hat{v})\le 2l_i,\\
J_{i,\mathcal A_i}(0)\hat{v}=0,\\
\rank\, M_j(0)\le l_j,\ \forall j\ne i,\\  
g_{1,\mc{A}_1}(0) = \cdots = g_{N,\mc{A}_N}(0)=0
\end{array}\right.\right\}. \ee
For any $p\in\pi_v^{-1}(\hat v)$, we have
$\rank J_{i,\mc A_i}(0)=l_i$, since otherwise
$(p,0)\in W^{1,i}$, contradicting
$p\notin\mathscr L^1$.
Moreover, since $J_{i,\mc A_i}(0)\hat v=0$ and
$\hat v\ne 0$, we must have $l_i<n_i$.

Assume that $l_i<n_i$ in the following.
For $p_i=(f_i,g_i)$, consider the matrix
\[
\widehat{M}_i(0,\hat{v}) = 
\left[
\begin{array}{cccccccc}
\nabla_{x_i}f_i(0)&
J_{i,\mc{A}_i}(0)^T&
0
\\
\nabla^2_{x_i}f_i(0)\hat{v}&
\nabla^2_{x_i}g_{i,\mc{A}_i}(0)\hat{v}&
J_{i,\mc{A}_i}(0)^T
\end{array}
\right].
\]
By the assumption that $d_{k,0,k}\ge 2$ and $d_{k,j,k}\ge 1$ for all $k\in[N]$
and $j\in[m_k]$,
the linear map
\be\label{eq:lin_map_surj}
\mc D(p_i)\coloneqq
\big(\widehat M_i(0,\hat v),\,J_{i,\mc A_i}(0)\hat v\big)
\ee
maps the full complex coefficient space of $p_i$ onto the linear space
\[
\mathscr V_i\coloneqq
\left\{
\left(
\begin{bmatrix}
a & B & 0\\
b & C & B
\end{bmatrix},
B^T\hat v
\right)
\,\middle|\,
\begin{array}{l}
a,b\in\cpx^{n_i},\quad B,C\in\cpx^{n_i\times l_i},\\
C_j=0\ \text{if } d_{i,j,i}<2
\end{array}
\right\},
\]
where $C_j$ denotes the $j$th column of $C$.
For each element of $\mathscr V_i$, let $\widetilde M$ denote its first component.
Consider the locally closed subset $\mathscr V_i^\circ\subseteq\mathscr V_i$ defined by
\[
\rank\widetilde M\le 2l_i,\qquad
B^T\hat v=0,\qquad \rank B=l_i.
\]
Denote the projection onto $p_i$ by $\pi_{p_i}$. 
It holds
\[
\pi_{p_i}\big(\pi_v^{-1}(\hat v)\big)
\subseteq \mc D^{-1}\big(\mathscr V_i^\circ\big).
\]
Moreover, we have
\be\label{codim:inv_image} \cod \pi_{p_i}\big(\pi_v^{-1}(\hat v)\big) \ge \cod \mc D^{-1}\big(\mathscr V_i^\circ\big) = 2n_i-l_i.\ee
To see this, we first note that $B^T\hat v=0$ is a system of $l_i$ linear equations in $B$, which contributes $l_i$ to the codimension.
For any fixed $B$ such that $\rank B=l_i$, 
the last $2l_i$ columns of $\widetilde M$ are linearly independent.
So there exists a $2l_i$-by-$2l_i$ submatrix of the last $2l_i$ columns of $\widetilde M$, denoted by $\widetilde M^{\circ}$, that is nonsingular.
Note that requiring $\rank\widetilde M\le 2l_i$ is equivalent to vanishing all its $(2l_i+1)$-by-$(2l_i+1)$ minors.
This is equivalent to vanishing all such minors which include the submatrix $\widetilde M^{\circ}$, and there are $2n_i-2l_i$ such minors .
All of them have at least one entry of $a$ or $b$ that does not included by any other such minors.
This implies 
\[\cod \mathscr V_i^\circ = l_i + 2n_i-2l_i = 2n_i-l_i.\]
We get (\ref{codim:inv_image}) by Lemma~\ref{lm:surj_dim}.
The conditions defining $\mc D^{-1}(\mathscr V_i^\circ)$ involve only the linear and quadratic coefficients of $p_i$.
In the meanwhile, the remaining conditions in (\ref{eq:base_fibre}) only involve other coefficients, namely, the linear coefficients of other players and the constant terms of the active constraints.
By (\ref{eq:cod_Mj0}), we further have 
\be\label{eq:cod_fibre}
\cod \pi_v^{-1}(\hat v)
\ge 2n_i-l_i+\sum_{j\ne i}(n_j-l_j)+\sum_{k=1}^N l_k=n+n_i.
\ee

For any fixed $\hat{v}$ such that $\hat{v}^T\hat{v} = 1$,
$\pi_v^{-1}(\hat v)$ is either empty or of codimension at least $n+n_i$.
Note that $\{v\in\cpx^{n_i}:v^Tv=1\}$ has codimension $1$.
By Lemma~\ref{lm:fibre_dimension} we have
\[
\cod W^{3,i}_0 \ge n+n_i+1,\quad \dim W^{3,i}_0 \le \dim \mathscr C-n-1.
\]
By Lemma~\ref{lm:shift}, it holds
\be \label{eq:dimW3i}\dim W^{3,i}\le \dim \mathscr C -1,\quad \forall i= 1\ddd N. \ee
Let
\[\mathscr L^3\coloneqq\mathscr L^1\cup
\operatorname{cl}\!\left(\bigcup_{i=1}^N\pi_p(W^{3,i})\right).\]
By Lemma~\ref{lm:failure_SOSC}, if an $H$-GNE $u$ with active sets $\mc A$ fails to satisfy the SOSC, then either $p\in\mathscr L^1$ or $(p,v,u)\in W^{3,i}$ for some $i$ and $v$, and both cases lead to $p\in\mathscr L^3$.
On the other hand, (\ref{eq:dim1}) and (\ref{eq:dimW3i}) imply that $\dim \mathscr L^3 < \dim \mathscr C$, 
so $\mathscr L^3$ is a proper Zariski closed subset of $\mathscr C$.
This completes the proof.
\end{proof}

\bibliographystyle{abbrv}
\bibliography{references}

\end{document}